\documentclass[12pt,reqno]{amsart}
\usepackage[margin=1in]{geometry}
\usepackage{amsmath,amssymb,amsthm,mathtools,mathrsfs}
\usepackage{enumitem,microtype,needspace}
\usepackage[hidelinks]{hyperref}
\usepackage{cleveref}
\newtheorem{theorem}{Theorem}[section]
\newtheorem{lemma}[theorem]{Lemma}

\newtheorem{proposition}[theorem]{Proposition}
\newtheorem{corollary}[theorem]{Corollary}
\theoremstyle{definition}
\newtheorem{definition}[theorem]{Definition}
\newtheorem{assumption}[theorem]{Assumption}
\newtheorem{example}[theorem]{Example}
\theoremstyle{remark}
\newtheorem{remark}[theorem]{Remark}
\newtheorem*{remark*}{Remark}
\crefname{claim}{Claim}{Claims}
\Crefname{claim}{Claim}{Claims}
\crefname{assumption}{Assumption}{Assumptions}
\Crefname{assumption}{Assumption}{Assumptions}
\crefname{example}{Example}{Examples}
\Crefname{example}{Example}{Examples}
\crefname{theorem}{Theorem}{Theorems}
\Crefname{theorem}{Theorem}{Theorems}
\crefname{lemma}{Lemma}{Lemmas}
\Crefname{lemma}{Lemma}{Lemmas}
\crefname{proposition}{Proposition}{Propositions}
\Crefname{proposition}{Proposition}{Propositions}
\crefname{corollary}{Corollary}{Corollaries}
\Crefname{corollary}{Corollary}{Corollaries}
\crefname{definition}{Definition}{Definitions}
\Crefname{definition}{Definition}{Definitions}
\crefname{remark}{Remark}{Remarks}
\Crefname{remark}{Remark}{Remarks}
\numberwithin{equation}{section}
\newcommand{\R}{\mathbb R}
\DeclareMathOperator{\Cr}{Cr}
\begin{document}
\title[Morse indices and graph limits]{Morse indices of Tonelli extremals\\
and their graph limits}

\author{Jinqiao Duan}
\address{School of Sciences, Great Bay University, Dongguan,
	Guangdong 523000, China}
\email{duan@gbu.edu.cn}
\thanks{The first author was partly supported by the NSFC (Grant No.~
	12141107), the Natural Science Foundation of Guangdong (Grant No.~
	2025A1515011188), the Cross Disciplinary Research Team on Data
	Science and Intelligent Medicine (2023KCXTD054), and the
	Guangdong--Dongguan Joint Research Fund (Grant No.~2023A1515140016).}
\author{Zhihao Zhao}
\address{School of Mathematics, China University of Mining and Technology, Xuzhou,
	Jiangsu 221000, China}

\email{zhaozh@cumt.edu.cn}
\thanks{The second author was partly supported by the NSFC (Grant No.~12401129).}

\keywords{Morse index, graph limit, Tonelli Lagrangian,
connecting orbit, Ma\~n\'e critical value, Dirichlet boundary conditions}
\subjclass[2020]{37J20, 58E07, 58J30}

\begin{abstract}
We study the Morse indices of fixed-time extremals of an autonomous
Tonelli Lagrangian. The extremals join prescribed equilibria and
their energies decrease to the Ma\~n\'e critical value. Under bounds
on the lengths and a condition on the critical rest points, we
obtain a connecting orbit $w$ from the graph limit. We prove that
the Morse index is lower semicontinuous in this limit. For hyperbolic
equilibria we express the index difference in terms of the boundary
momenta of Jacobi fields. Under a positivity condition at the two
equilibria, the index difference plus the Dirichlet nullity is at
most $\dim\ker J_w-1$, where $J_w$ is the Jacobi operator along $w$.
In particular, if $\ker J_w=\R\dot w$, the indices agree and the
finite extremals are eventually nondegenerate along the selected
subsequence. An example shows that the estimate is sharp even when
all the curves have the same normalized arc-length parametrization.
\end{abstract}
\maketitle

\section{Introduction}\label{sec:intro}

Let $L\colon\R^n\times\R^n\to\R$ be an autonomous Tonelli Lagrangian.
Given $x^-,x^+\in\R^n$ and $T>0$, we consider the action functional
\[
 \mathcal A_T(x)=\int_0^T L(x(t),\dot x(t))\,dt,\qquad
 x(0)=x^-,\quad x(T)=x^+ .
\]
The corresponding Euler--Lagrange equation is
\begin{equation}\label{eq:EL}
 \frac{d}{dt}L_v(x,\dot x)=L_x(x,\dot x).
\end{equation}
Since $L$ is autonomous, the energy
\begin{equation}\label{eq:energy}
 E(x,v)=L_v(x,v)\cdot v-L(x,v)
\end{equation}
is constant along each solution of \eqref{eq:EL}.

We are interested in solutions of \eqref{eq:EL} which join two
equilibria in infinite time. If $w\colon\R\to\R^n$ is such a
solution, then
\begin{equation}\label{eq:connection}
 (w(t),\dot w(t))\longrightarrow(x^\pm,0)
       \quad\text{as }t\to\pm\infty
\end{equation}
and $E(w,\dot w)=E(x^-,0)=E(x^+,0)$. On a finite interval
$[a,b]$ the restriction of $w$ joins $w(a)$ to $w(b)$. 
To
approximate $w$ with the endpoints fixed at $x^-$ and $x^+$,
we consider solutions of \eqref{eq:EL} with slightly higher
energy. We compare their Morse indices with that of $w$.

We assume that the common rest energy is the Ma\~n\'e critical
value $E^*=c_u(L)<\infty$. Recall that $c_u(L)$ is the least
constant $h$ for which $L+h$ has nonnegative action on every
smooth closed curve; see\eqref{eq:mane-def}. Taking constant curves gives $E(x,0)\le E^*$.
We denote the set of critical rest points by
\[
 \Cr(L)=\{x\in\R^n:E(x,0)=E^*\}.
\]
Since $E(x,0)=-L(x,0)$, we have $L_x(x,0)=0$ for each
$x\in\Cr(L)$. Thus the solution through $(x,0)$ is constant.

Let $x^\pm\in\Cr(L)$. Consider a sequence of nonconstant solutions
$\gamma_j\colon[0,T_j]\to\R^n$ of \eqref{eq:EL} satisfying
\begin{equation}\label{eq:finite-orbits}
 \gamma_j(0)=x^-,\quad \gamma_j(T_j)=x^+,\quad
 E(\gamma_j,\dot\gamma_j)=k_j>E^*,\quad k_j\downarrow E^* .
\end{equation}
Note that $E(x,v)>E(x,0)$ for $v\ne0$ by strict convexity in $v$.
A nonconstant solution starting at $x^-$ has nonzero initial
velocity. Hence $k_j>E^*$. The convergence $k_j\downarrow E^*$
is assumed in \eqref{eq:finite-orbits}.

As $k_j\downarrow E^*$, the velocities at the two endpoints tend
to zero. The travel times can thus be large even for curves of
bounded length. To compare the curves on a common interval, let
$\phi_j\colon[0,1]\to\R^n$ be the normalized arc-length
parametrization of $\gamma_j$. We call a uniform limit of a
subsequence of $\{\phi_j\}$ a \emph{graph limit}.

Suppose that the lengths of $\gamma_j$ are bounded above and
bounded away from zero. Then a graph limit $\phi_*$ exists.
At energy $E^*$ a solution which reaches a point of $\Cr(L)$
has zero velocity there and hence is constant. We therefore
assume that
\begin{equation}\label{eq:single-contact-main}
 \phi_*^{-1}(\Cr(L))=\{0,1\},
\end{equation}
By \cref{thm:graph-limit}, $\phi_*$ is the normalized arc-length
parametrization of a solution $w$ of \eqref{eq:EL} at energy
$E^*$ satisfying \eqref{eq:connection}. The orbit $w$
is heteroclinic if $x^-\ne x^+$ and homoclinic if $x^-=x^+$.
After a translation of time and passage to a further subsequence,
$\gamma_j$ and $\dot\gamma_j$ converge to $w$ and $\dot w$
uniformly on the translated intervals. We fix this subsequence
throughout the paper.

Our approach to this approximation problem is motivated by
variational methods for transition paths. In the geometric
minimum action method,
Heymann and Vanden-Eijnden~\cite[Proposition~2.1]{HVE2008}
minimized the Freidlin--Wentzell action over the time
parametrizations of a given curve. Du, Li, Li and Ren
\cite[Theorems~2 and~3]{DLLR2021} studied graph limits of
minimizers of the Onsager--Machlup action as the prescribed time
tends to infinity. They proved that the limiting curve is an
extremal of the abbreviated action at the limiting energy.

However, such a curve need not minimize the abbreviated action. For instance,
in \cite[Section~4.2, Case~1]{DLLR2021} the limiting curve $\phi$
goes from $x_s$ to $0$ and then to $x_f$, where $0<x_s<x_f$.
In this example the speed vanishes at an interior point of the
limiting curve. Under our assumption \eqref{eq:single-contact-main} it vanishes only at the
two endpoints.

A necessary condition for local minimality at a fixed time is
that the second variation be nonnegative. More generally, the
Morse index of an extremal is the maximal dimension of a subspace
on which the second variation is negative definite. We study
whether this index is preserved in the graph limit.

We use arc length to compare the curves and physical time to take
variations. Denote by $m_D^-(\gamma_j)$ the Morse index of
$\mathcal A_{T_j}$ at $\gamma_j$ with both endpoints and $T_j$
fixed. The variations need not preserve the energy. Denote by
$m^-(w)$ the index of the second variation along $w$ on
$H^1(\R;\R^n)$. By \cref{prop:lower},
\[
 m^-(w)\le\liminf_{j\to\infty}m_D^-(\gamma_j).
\]
In particular, if each $\gamma_j$ is a fixed-time local minimum
in the $C^1$ topology, then $m^-(w)=0$.

For comparison, consider the restrictions of \(w\) to intervals \(I_j\) expanding to \(\mathbb R\). If $m^-(w)<\infty$, then
\[
 m_D^-(w|_{I_j})=m^-(w)\qquad\text{for all large }j.
\]
Indeed, extension by zero gives the upper bound. For the lower
bound we approximate a basis of a maximal negative subspace by
compactly supported fields. In \eqref{eq:finite-orbits} the
endpoints are prescribed independently of $j$. However, the extremals
and the coefficients of their Jacobi equations both vary with $j$.

Beyn and Lorenz~\cite{BeynLorenz1999} studied finite-interval
approximations of the spectrum of a travelling wave. For a scalar
Allen--Cahn front, Bertini, Brassesco and Butt\`a~\cite[Theorem~3.2]{BBB2008}
estimated the small Dirichlet eigenvalue at a translated whole-line
profile. In our problem several eigenvalues may approach zero
along the sequence $\{\gamma_j\}$.

Suppose that the equilibria $(x^\pm,0)$ are hyperbolic, then ...; see . Let
$J_w$ and $J_{j,D}$ be the Jacobi operators along $w$ and
$\gamma_j$, respectively, with Dirichlet boundary conditions
in the finite case. Since $w(t+s)$ satisfies \eqref{eq:EL} for
each $s\in\R$, differentiation with respect to $s$ at $s=0$ gives
the Jacobi equation for $\dot w$. By hyperbolicity, $\dot w$
decays exponentially at both ends. Thus
\[
             0\ne\dot w\in\ker J_w .
\]
Similarly, $\dot\gamma_j$ satisfies the Jacobi equation along
$\gamma_j$. 

Set
\[
 \nu(w)=\dim\ker J_w,\quad d_j=\dim\ker J_{j,D},\quad
 \mathfrak b_j=m_D^-(\gamma_j)-m^-(w).
\]
By \cref{lem:spectral-stability}, exactly $\nu(w)$ eigenvalues
of $J_{j,D}$ tend to zero, counted with multiplicity. Among them
$\mathfrak b_j$ are negative and $d_j$ are zero for all large $j$.
Hence
\begin{equation}\label{eq:intro-basic}
  0\le\mathfrak b_j,\qquad \mathfrak b_j+d_j\le\nu(w).
\end{equation}
In particular, if $\ker J_w=\R\dot w$, there is only one
eigenvalue $\lambda_j$ tending to zero, and
\[
 m_D^-(\gamma_j)=m^-(w)+\mathbf1_{\{\lambda_j<0\}} .
\]
Thus the indices agree if $\lambda_j\ge0$. To obtain
nondegeneracy as well, we need $\lambda_j>0$.

\subsection*{Main result}
We give a sufficient condition for the positivity of at least
one of the $\nu(w)$ eigenvalues tending to zero. This condition
involves only the linearizations at the two equilibria.

Let $P_\pm=L_{vv}(x^\pm,0)$ and $Q_\pm=L_{vx}(x^\pm,0)$.
For the linearized equation at either equilibrium we use the
coordinates $(p,u)$, where $p=P_\pm\dot u+Q_\pm u$.
By \cref{lem:slopes}, the stable subspace at $x^-$ and the
unstable subspace at $x^+$ are given, respectively, by
\[
 \{(G_-^s u,u):u\in\R^n\},\qquad
 \{(G_+^u u,u):u\in\R^n\},
\]
where $G_-^s$ and $G_+^u$ are symmetric. Put
$Q_\pm^{\rm sym}=(Q_\pm+Q_\pm^{\mathsf T})/2$.

\begin{theorem}\label{thm:main}
Let $x^\pm\in\Cr(L)$ and let $\gamma_j$ be solutions of
\eqref{eq:EL} satisfying \eqref{eq:finite-orbits}. Assume that
their lengths are bounded above and bounded away from zero.
Suppose that the graph
limit $\phi_*$ satisfies \eqref{eq:single-contact-main}, and
let $w$ be the corresponding connecting orbit. Assume that the
two equilibria are hyperbolic and that
\[
 Q_-^{\rm sym}-G_-^s>0,\qquad G_+^u-Q_+^{\rm sym}>0.
\]
Then for all sufficiently large $j$ in the selected subsequence,
\begin{equation}\label{eq:intro-bound}
 0\le\mathfrak b_j,\qquad
 \mathfrak b_j+d_j\le\nu(w)-1.
\end{equation}
In particular, if $\ker J_w=\R\dot w$, then
\[
 m_D^-(\gamma_j)=m^-(w),\qquad \ker J_{j,D}=\{0\}.
\]
\end{theorem}

For $L(x,v)=\frac12|v|^2+W(x)$ with $\min W=0$, it suffices
that $x^\pm$ are nondegenerate minima of $W$. Indeed, in this
case $Q_\pm=0$ and $G_\pm^u=-G_\pm^s=\sqrt{D^2W(x^\pm)}$
(see \cref{cor:mechanical}).

The estimate \eqref{eq:intro-bound} is sharp. In
\cref{ex:index-gap-one} all the normalized curves are
$\phi_*(\alpha)=(\pi\alpha,0)$. The limiting orbit has index
zero and nullity two. The two eigenvalues tending to zero are
$2k_j$ and $-4k_j$. Thus the index drops from one to zero
although the graph is unchanged. In \cref{rem:zero-index} the
index stays zero. Each finite path is a strict local minimum
at its prescribed time, whereas the limiting graph fails to
minimize the abbreviated action locally.

For a given connecting orbit, Hu, Portaluri, Wu and
Xing~\cite{hupwx} related its Morse index to the stable and
unstable subspaces. To compare $w$ with $\gamma_j$, we choose
an interior point at which both half-line Dirichlet problems
have trivial kernel. Prescribe a common value $z$ there for the
Jacobi fields on the two sides. Denote their momentum difference
by $D_jz$ for zero outer boundary values and by $D_0z$ for decay
at infinity. The two half-interval indices stabilize separately.
By \cref{thm:dirichlet-approximation} we have
\[
 \mathfrak b_j=n_-(D_j)-n_-(D_0),\qquad D_j\to D_0 ,
\]
where $n_-$ denotes the number of negative eigenvalues counted
with multiplicity. To use the velocity field $\dot\gamma_j$, we
also allow nonzero values at the two endpoints. After eliminating
the invertible block of $D_j$, we obtain a form on $\ker D_0$.
Under the hypotheses of \cref{thm:main} the endpoint velocities
give a positive direction for this form. This accounts for the
improvement from \eqref{eq:intro-basic} to \eqref{eq:intro-bound}
(see \cref{thm:endpoint-stabilization}).

For the Freidlin--Wentzell action of a gradient diffusion,
\cref{cor:gradient-escape} gives an application to local
minimality. If $x^-$ is a nondegenerate minimum and $x^+$ is a
nondegenerate saddle of index one, the finite paths in the
selected subsequence are strict local minima for all large $j$.

\section{Graph limits of Tonelli extremals}\label{sec:tonelli}

\subsection{The critical level and the endpoint velocities}
Throughout this section $L\in C^2(\R^n\times\R^n)$, $L_{vv}$ is
positive definite and $L(x,v)/|v|\to\infty$ as $|v|\to\infty$
locally uniformly in $x$. Let $H$ be the Hamiltonian associated
with $L$. By the Legendre transform we have
\[
 p=L_v(x,v),\qquad v=H_p(x,p),\qquad
 H(x,p)=\sup_{u\in\R^n}\{p\cdot u-L(x,u)\}.
\]
In particular, $H(x,L_v(x,v))=E(x,v)$.

The Ma\~n\'e critical value gives an upper bound for the energy at
rest. Recall that on $\R^n$ it is defined by
\begin{equation}\label{eq:mane-def}
 c_u(L)=\inf\left\{h\in\R:
 \int_0^T (L(\eta,\dot\eta)+h)\,dt\ge0
 \text{ for every smooth closed curve }\eta\right\},
\end{equation}
where $T>0$ is arbitrary. We assume that $E^*=c_u(L)<\infty$.
Taking $\eta(t)\equiv x$ and $h=E^*$ in \eqref{eq:mane-def},
we obtain $T(L(x,0)+E^*)=T(E^*-E(x,0))\ge0$. Thus
\begin{equation}\label{eq:energy-below-critical}
 E_0(x):=E(x,0)=-L(x,0)\le E^* .
\end{equation}
Equality holds precisely at the points of $\Cr(L)$. In particular,
if $\Cr(L)\ne\varnothing$, then $\max E_0=c_u(L)$, and at each
$x\in\Cr(L)$ we have $L_x(x,0)=-\nabla E_0(x)=0$. Hence $(x,0)$
is an equilibrium of \eqref{eq:EL}.

\begin{assumption}\label[assumption]{ass:H}
Let $x^\pm\in\Cr(L)$ and let $\gamma_j$ be nonconstant solutions of
\eqref{eq:EL} satisfying \eqref{eq:finite-orbits}. Assume that
\[
 0<\underline\ell\le \ell_j:=\int_0^{T_j}|\dot\gamma_j(t)|\,dt
 \le\bar\ell<\infty .
\]
\end{assumption}
If $x^-\ne x^+$, the lower bound follows from
$\ell_j\ge |x^+-x^-|$. When $x^-=x^+$, it rules out a
sequence of loops of vanishing length.

We first obtain a velocity bound of $\gamma_j$ independent of the travel times.
Since $|\gamma_j(t)-x^-|\le\ell_j$ for $0\le t\le T_j$, all the
curves lie in $K=\overline B(x^-,\bar\ell)$. For $p\ne0$, taking
$u=p/|p|$ in the definition of $H$ gives
\[
 H(x,p)\ge |p|-\max_{y\in K,\,|u|=1}L(y,u),\qquad x\in K .
\]
For $p=0$ the same inequality follows by taking any unit vector $u$.
Let $p_j=L_v(\gamma_j,\dot\gamma_j)$ denote the momenta of $\gamma_j$. Since $H(\gamma_j,p_j)=k_j\le k_1$,
the momenta $p_j$ are uniformly bounded. Thus the pairs
$(\gamma_j,p_j)$ lie in a common compact set. By the continuity
of $H_p$, there exists $M>0$ such that
\begin{align*}
    |\dot\gamma_j|=|H_p(\gamma_j,p_j)|\le M,\qquad \forall j.
\end{align*}

To estimate the speed of $\gamma_j$ near $x^\pm$, we compare the energy with
the energy at rest points. Differentiating $E(x,sv)$ in \eqref{eq:energy}
with respect to $s$ and integrating from $0$ to $1$, we obtain
\[
 E(x,v)-E_0(x)=\int_0^1s\,v^{\mathsf T}L_{vv}(x,sv)v\,ds .
\]
On the compact set $K\times\overline B(0,M)$, we take $0<c\le C$ such that $cI_n\leq L_{vv}\leq CI_n$. Then
\begin{equation}\label{eq:velocity-gap}
 \tfrac c2 |v|^2\le E(x,v)-E_0(x)\le \tfrac C2 |v|^2.
\end{equation}
Since $k_j>E^*\ge E_0(\gamma_j(t))$, it follows that
$\dot\gamma_j(t)\ne0$ for every $t\in[0,T_j]$. At the endpoints
we have $E_0(x^\pm)=E^*$, and \eqref{eq:velocity-gap} gives
\begin{equation}\label{eq:endpoint-velocities}
 \frac{2(k_j-E^*)}{C}\le|\dot\gamma_j(t)|^2
       \le\frac{2(k_j-E^*)}{c},\qquad t\in\{0,T_j\}.
\end{equation}

\subsection{Graph convergence of $\{\gamma_j\}$}\label{subsec:connecting-limit}
Although the speed is positive along each $\gamma_j$, the two
endpoint speeds tend to zero by \eqref{eq:endpoint-velocities}.
To compare the curves on a common interval, we set
\[
 A_j(t)=\ell_j^{-1}\int_0^t|\dot\gamma_j(r)|\,dr .
\]
Thus $A_j(t)$ is the fraction of the length traversed by time $t$.
Since $A_j'>0$, the map $A_j$ has an inverse
$\tau_j\colon[0,1]\to[0,T_j]$. By the inverse
function theorem and the chain rule,
\begin{equation}\label{eq:tau-k}
 \tau_j'(\alpha)=\frac{1}{A_j'(\tau_j(\alpha))}
    =\frac{\ell_j}{|\dot\gamma_j(\tau_j(\alpha))|}.
\end{equation}
Put
\begin{align*}
    \phi_j=\gamma_j\circ\tau_j,\qquad s_j(\alpha)=|\dot\gamma_j(\tau_j(\alpha))|.
\end{align*}
Then $
 |\phi_j'(\alpha)|=\ell_j$, which gives a common Lipschitz bound for the
$\phi_j$. 

\begin{proposition}\label[proposition]{thm:graph-limit}
Suppose that \cref{ass:H} holds.
\begin{enumerate}[label=\textup{(\roman*)},leftmargin=2.5em]

\item There exists a subsequence such that
\[
 \ell_j\to\ell_*>0,\qquad
 \phi_j\to\phi_*\quad\text{uniformly on }[0,1].
\]

\item Fix $\beta\in(0,1)$ and put
\begin{equation}\label{eq:time-shift}
 \zeta_j=\tau_j(\beta),\qquad
 I_j=[a_j,b_j]=[-\zeta_j,T_j-\zeta_j],\qquad
 \widehat\gamma_j(t)=\gamma_j(t+\zeta_j).
\end{equation}
Then $a_j\to-\infty$ and $b_j\to+\infty$.

\item Suppose that the graph limit $\phi_*$ in \textup{(i)}
satisfies \eqref{eq:single-contact-main}. Along a further
subsequence,
\[
 \widehat\gamma_j\longrightarrow w
 \quad\text{in }C^2_{\rm loc}(\R;\R^n),
\]
where $w$ is a nonconstant solution of \eqref{eq:EL}
at energy $E^*$ satisfying \eqref{eq:connection}.
Moreover,
\[
 w(0)=\phi_*(\beta),\qquad
 \int_\R|\dot w(t)|\,dt=\ell_*.
\]
The normalized arc-length parametrization of $w$ is $\phi_*$.

\item Along the same subsequence as in \textup{(iii)},
we have
\begin{equation}\label{eq:phase-uniform}
 \sup_{t\in I_j}\bigl(
 |\widehat\gamma_j(t)-w(t)|+
 |\dot{\widehat\gamma}_j(t)-\dot w(t)|\bigr)
 \longrightarrow0.
\end{equation}

\end{enumerate}
\end{proposition}

\begin{proof}
\textup{(i)}
By \eqref{eq:tau-k} and \cref{ass:H}, the maps $\phi_j$
are $\bar\ell$-Lipschitz and take values in $K$.
The assertion follows from the Arzel\`a--Ascoli theorem
and the compactness of $[\underline\ell,\bar\ell]$.

\smallskip
\noindent\textup{(ii)}
Put $\delta_j=k_j-E^*$ and, for $\alpha\in[0,1]$, let
$d_-(\alpha)=\alpha$ and $d_+(\alpha)=1-\alpha$.
Since $\nabla E_0(x^\pm)=0$, Taylor's formula on the convex set
$K$ gives
\[
 0\le E^*-E_0(x)\le C_1|x-x^\pm|^2,\qquad
 C_1=\tfrac12\max_K\|D^2E_0\| .
\]
By \eqref{eq:tau-k}, $|\phi_j(\alpha)-x^\pm|\le\bar\ell d_\pm(\alpha)$.
Combining this estimate with the lower bound in
\eqref{eq:velocity-gap} and the identity
$k_j-E_0(\phi_j(\alpha))=\delta_j+E^*-E_0(\phi_j(\alpha))$, we obtain
\[
 s_j(\alpha)^2\le \frac{2}{c}
    \bigl(\delta_j+C_1\bar\ell^2 d_\pm(\alpha)^2\bigr)
 \le C_2\bigl(\delta_j+d_\pm(\alpha)^2\bigr),
 \quad C_2=\tfrac2c\max\{1,C_1\bar\ell^2\}.
\]
Choose $0<\varepsilon<\min\{\beta,1-\beta\}$. Since
$-a_j=\int_0^\beta\tau_j'(\alpha)\,d\alpha$ and
$b_j=\int_\beta^1\tau_j'(\alpha)\,d\alpha$, integration over
$[0,\varepsilon]$ and $[1-\varepsilon,1]$, respectively, yields
\[
 \min\{-a_j,b_j\}\ge
 \frac{\underline\ell}{\sqrt{C_2}}\int_0^\varepsilon
        \frac{dr}{\sqrt{\delta_j+r^2}}\longrightarrow\infty .
\]
\smallskip
\noindent\textup{(iii)}
By \textup{(ii)}, every bounded time interval is contained
in $I_j$ for all sufficiently large $j$.
 On such an interval the pairs
$(\widehat\gamma_j,L_v(\widehat\gamma_j,\dot{\widehat\gamma}_j))$
take values in a common compact set. Hamilton's equations
$\dot x=H_p$ and $\dot p=-H_x$ give a uniform bound on their
derivatives. Applying the Arzel\`a--Ascoli theorem on $[-N,N]$,
$N=1,2,\ldots$, and taking a diagonal subsequence, we obtain
a locally uniform limit $(w,p)$. Passing to the limit in the
integral equations, we see that $(w,p)$ solves Hamilton's equations
with $H(w,p)=E^*$. Hence $w$ satisfies \eqref{eq:EL}.
The velocities converge locally uniformly by $\dot x=H_p(x,p)$.
The convergence $\widehat\gamma_j\to w$ in $C^2_{\rm loc}$ now
follows from the identity
\[
 \ddot x=L_{vv}(x,\dot x)^{-1}
 \bigl(L_x(x,\dot x)-L_{vx}(x,\dot x)\dot x\bigr),
\]
which follows by expanding the derivative in \eqref{eq:EL}.

It remains to show that $w$ traverses the entire limiting curve.
In the translated time coordinate we have
\[
 \alpha_j(t)=A_j(t+\zeta_j)
   =\beta+\frac1{\ell_j}\int_0^t|\dot{\widehat\gamma}_j(r)|\,dr .
\]
Since $\ell_j\to\ell_*>0$ and the velocities converge locally
uniformly, $\alpha_j\to\alpha$ in $C^1_{\rm loc}$. Passing to the
limit in $\widehat\gamma_j=\phi_j\circ\alpha_j$, we obtain
\begin{equation}\label{eq:limit-alpha}
 w=\phi_*\circ\alpha,\qquad
 \dot\alpha=|\dot w|/\ell_*,\qquad
 \alpha(0)=\beta,\qquad 0\le\alpha\le1 .
\end{equation}
By \eqref{eq:single-contact-main}, $E_0(w(0))=E_0(\phi_*(\beta))<E^*$,
so $\dot w(0)\ne0$. If $\dot w(t_0)=0$ at some finite $t_0$, then
$E_0(w(t_0))=E^*$ and $w(t_0)\in\Cr(L)$. By uniqueness for
Hamilton's equations, $w$ would be constant. Thus $\dot\alpha>0$
on $\R$.

Suppose that $\lim_{t\to+\infty}\alpha(t)=r\in(0,1)$. Then
$E^*-E_0(w(t))\to E^*-E_0(\phi_*(r))>0$ by \eqref{eq:single-contact-main}.
It follows from \eqref{eq:velocity-gap} that $\dot\alpha=|\dot w|/\ell_*$
is bounded away from zero for large $t$, contrary to $\alpha\le1$.
Thus $\alpha(+\infty)=1$. Similarly, $\alpha(-\infty)=0$.
By continuity of $\phi_*$ we have $w(t)\to x^\pm$ as $t\to\pm\infty$,
and \eqref{eq:velocity-gap} implies $\dot w(t)\to0$. This proves
\eqref{eq:connection}. Integrating \eqref{eq:limit-alpha} gives
$\int_\R|\dot w|=\ell_*$. Since $\phi_*=w\circ\alpha^{-1}$ on $(0,1)$,
$\phi_*$ is the normalized arc-length parametrization of $w$.

\smallskip
\noindent\textup{(iv)} Given $\varepsilon>0$,
choose $0<\rho<\varepsilon$ so that
$E^*-E_0(x)<c\varepsilon^2/4$ on $B_\rho(x^-)\cup B_\rho(x^+)$.
For $k_j-E^*<c\varepsilon^2/4$, \eqref{eq:velocity-gap} bounds
the speed of each of $\widehat\gamma_j$ and $w$ by $\varepsilon$
whenever its position lies in either ball.
By continuity of $\phi_*$ and uniform convergence of $\phi_j$,
there exists $\sigma\in(0,1/2)$ such that, for all large $j$,
both $\phi_j$ and $\phi_*$ map $[0,2\sigma]$ into $B_\rho(x^-)$
and $[1-2\sigma,1]$ into $B_\rho(x^+)$.
Choose $T>0$ with $\alpha(-T)<\sigma$ and $\alpha(T)>1-\sigma$.
Since $\alpha_j(\pm T)\to\alpha(\pm T)$ and $\alpha_j$ is increasing,
for all sufficiently large $j$ we have
\[
 \alpha_j([a_j,-T])\subset[0,2\sigma],\qquad
 \alpha_j([T,b_j])\subset[1-2\sigma,1].
\]
The same inclusions hold for $\alpha$. Thus on each of the two
outer intervals the positions differ by at most $2\rho$ and the
velocities by at most $2\varepsilon$. The sum in
\eqref{eq:phase-uniform} is bounded by $4\varepsilon$ there.
On $[-T,T]$ it converges uniformly to zero. This proves
\eqref{eq:phase-uniform}.
\end{proof}

For variations with support in a fixed bounded interval, the
local $C^1$ convergence suffices to compare the second
variations. The estimate \eqref{eq:phase-uniform} also gives
control of their coefficients when the supports vary with $j$.

\section{Second variations and boundary momenta}\label{sec:prelim}

\subsection{The fixed-time index form}\label{subsec:frames}
In taking the second variation along $\gamma_j$, we fix both
endpoints and the travel time $T_j$. For the relation between
the fixed-time and free-time indices of the same extremal, see
\cite{ZD2026}. Let $x$ be an extremal on an interval $I$ and set
\begin{equation}\label{eq:lagrangian-coefficients}
 (P,Q,R)(t)=(L_{vv},L_{vx},L_{xx})(x(t),\dot x(t)).
\end{equation}
For $\xi,\eta\in C_c^\infty(I^\circ;\R^n)$, differentiating the
action twice along $x$ gives the index form
\begin{equation}\label{eq:index-form}
 q_I[\xi,\eta]=\int_I\bigl(
 \dot\xi^{\mathsf T}P\dot\eta+\dot\xi^{\mathsf T}Q\eta+
 \xi^{\mathsf T}Q^{\mathsf T}\dot\eta+\xi^{\mathsf T}R\eta\bigr)\,dt,
\end{equation}
where we simply write $ q_I[\xi]=q_I[\xi,\xi].$
When $I=\R$, we take the derivatives on any bounded interval
containing the supports of $\xi$ and $\eta$. This definition only
requires the action along compactly supported variations of $x$.
Indeed, for a general Tonelli Lagrangian the action on $H^1$ may
take infinite values or fail to be twice Fr\'echet differentiable
\cite{Abbondandolo2013,AbbondandoloSchwarz2009}.

For bounded coefficients $P,Q,R$, the integral in
\eqref{eq:index-form} defines a continuous bilinear form on
$H^1(I)=H^1(I;\R^n)$. By density, the second variation for fixed
endpoints extends to
\[
 H_0^1(I)=\{u\in H^1(I):u=0\text{ at every finite endpoint of }I\}.
\]
In particular, $H_0^1(\R)=H^1(\R)$. We denote the coefficients
along $w$ and $\widehat\gamma_j$ by $(P,Q,R)$ and $(P_j,Q_j,R_j)$,
respectively. The corresponding forms are
\[
 q=q_\R\quad\text{on }H^1(\R),\qquad
 q_j=q_{j,I_j}\quad\text{on }H_0^1(I_j),
\]
where $q_{j,I}$ denotes \eqref{eq:index-form} on $I\subset I_j$
with coefficients $(P_j,Q_j,R_j)$.

For a quadratic form $q$, let $m^-(q)$ denote the maximal
dimension of a subspace on which $q$ is negative definite.
Thus $m^-(w)=m^-(q)$ and $m_D^-(\gamma_j)=m^-(q_j)$. See the definition of $m_D^-$ in Introduction.

\begin{proposition}\label[proposition]{prop:lower}
Along the subsequence of \cref{thm:graph-limit},
\[
 m^-(w)\le\liminf_{j\to\infty}m_D^-(\gamma_j).
\]
In particular, if the $\gamma_j$ are fixed-time local minimizers
in the $C^1$ topology, then $q\ge0$ and $m^-(w)=0$.
\end{proposition}
\begin{proof}
Let $\xi\in C_c^\infty(\R;\R^n)$. For all sufficiently large $j$
we have $\operatorname{supp}\xi\subset I_j^\circ$. By the local
$C^1$ convergence in \cref{thm:graph-limit}, $q_j[\xi]\to q[\xi]$.

Let $V\subset H^1(\R)$ be a negative subspace of $q$ of dimension
$m<\infty$. Approximate a basis of $V$ in $H^1$ by compactly
supported smooth fields $\xi_1,\ldots,\xi_m$. By continuity of
$q$, the matrix $(q[\xi_r,\xi_s])_{r,s=1}^m$ is still negative
definite for a sufficiently close approximation. By polarization,
$q_j[\xi_r,\xi_s]\to q[\xi_r,\xi_s]$ for every $r,s$. Hence
$(q_j[\xi_r,\xi_s])_{r,s=1}^m$ is negative definite for all large
$j$, and $m^-(q_j)\ge m$. Since $V$ was arbitrary, this proves
the inequality.

If $\gamma_j$ is a local minimum in the $C^1$ topology, the
second derivative along every smooth variation with fixed endpoints
is nonnegative. By density $q_j\ge0$ on $H_0^1(I_j)$. The last
assertion follows.
\end{proof}

To estimate $m^-(q_j)$ from above, we must allow the negative
subspaces to vary with $j$. The supports of their elements need
not lie in a fixed bounded interval. By \eqref{eq:phase-uniform}
and the uniform continuity of $D^2L$ on the common compact set
of positions and velocities, the differences $P_j-P$, $Q_j-Q$
and $R_j-R$ tend to zero uniformly on $I_j$.

\subsection{Jacobi operators on expanding intervals}
We consider the index forms \eqref{eq:index-form} for general
continuous real $n\times n$ matrix functions $(P(t),Q(t),R(t))_{t\in\R}$
and $(P_j(t),Q_j(t),R_j(t))_{t\in I_j}$ for $I_j=[a_j,b_j]$, where $a_j\to-\infty$
and $b_j\to+\infty$. 

Let $u\in H_0^1(I)$. We define its momentum and
the Jacobi differential expression by
\begin{equation}\label{eq:jacobi}
 p_u=P\dot u+Qu,\qquad
 \mathcal J u=-\dot p_u+Q^{\mathsf T}\dot u+Ru .
\end{equation}
We use $p_{j,u}$ and $\mathcal J_j u$ for the corresponding
expressions on $I_j$. 

When $P>0$, substituting
$\dot u=P^{-1}(p_u-Qu)$ into $\dot p_u=Q^{\mathsf T}\dot u+Ru$
shows that $\mathcal J u=0$ is equivalent to
\begin{equation}\label{eq:linearized}
 \frac{d}{dt}\binom{p_u}{u}
 =\mathscr A(P,Q,R)\binom{p_u}{u},\qquad
 \mathscr A(P,Q,R)=
 \begin{pmatrix}
 Q^{\mathsf T}P^{-1}& R-Q^{\mathsf T}P^{-1}Q\\
 P^{-1}&-P^{-1}Q
 \end{pmatrix}.
\end{equation}

We consider the following Assumption \ref{ass:operator-family}.
 We write
$\|A\|_{\infty,I}=\sup_{t\in I}\|A(t)\|$.
\begin{assumption}
\label[assumption]{ass:operator-family}
\begin{enumerate}[label=\textup{(\roman*)},leftmargin=3em]
\item There are constants $p_0,C_0>0$, independent of $j$, such that
\begin{equation}\label{eq:spectral-coefficients}
P_j=P_j^{\mathsf T}\ge p_0I_n,\qquad R_j=R_j^{\mathsf T},\qquad
\|P_j\|_{\infty,I_j}+\|Q_j\|_{\infty,I_j}
 +\|R_j\|_{\infty,I_j}\le C_0.
\end{equation}
The same bounds and symmetry conditions hold for $P,Q,R$ on
$\mathbb R$.
\item The coefficients converge uniformly on $I_j$,
\begin{equation}\label{eq:uniform-coefficient-comparison}
\varepsilon_j:=\|P_j-P\|_{\infty,I_j}
 +\|Q_j-Q\|_{\infty,I_j}+\|R_j-R\|_{\infty,I_j}\longrightarrow0.
\end{equation}
\item There are constant matrices $P_\pm,Q_\pm,R_\pm$ such that
$(P(t),Q(t),R(t))\to(P_\pm,Q_\pm,R_\pm)$ as $t\to\pm\infty$.
The two limiting matrices
\begin{equation}\label{eq:asymptotic-systems}
 \mathscr A_\pm=\mathscr A(P_\pm,Q_\pm,R_\pm)
\end{equation}
are hyperbolic, i.e., $\sigma(\mathscr A_\pm)\cap i\R=\varnothing$.
\end{enumerate}
\end{assumption}

Under \cref{ass:operator-family}, the index forms have a common
lower bound in $L^2$. Indeed, by Young's inequality,
\[
 2|\dot u^{\mathsf T}Qu|
 \le \tfrac{p_0}{2}|\dot u|^2+\tfrac{2C_0^2}{p_0}|u|^2 .
\]
Since $P\ge p_0 I_n$ and $R\ge-C_0 I_n$, integration gives
\[
 q_I[u]\ge \tfrac{p_0}{2}\|\dot u\|_{L^2(I)}^2
      -\bigl(C_0+2C_0^2/p_0\bigr)\|u\|_{L^2(I)}^2 .
\]
For the upper bound, use $2|\dot u||u|\le|\dot u|^2+|u|^2$
in \eqref{eq:index-form}. Taking $c=1+C_0+2C_0^2/p_0$,
$c_1=\min\{1,p_0/2\}$ and $c_2=c+2C_0$, we obtain
\begin{equation}\label{eq:shifted-form-equivalence}
 c_1\|u\|_{H^1(I)}^2\le q_I[u]+c\|u\|_{L^2(I)}^2
              \le c_2\|u\|_{H^1(I)}^2 .
\end{equation}
The same estimate holds for $q_{j,I}$ on every subinterval
$I\subset I_j$ with the same constants $c,c_1,c_2$. Thus $q$ and
$q_j$ are closed and bounded below. 
 By the representation theorem \cite[Theorem~2.14]{Teschl2014}, they determine self-adjoint operators \(J\) in \(L^2(\mathbb R;\mathbb R^n)\) and \(J_{j,D}\) in \(L^2(I_j;\mathbb R^n)\), respectively. By the spectral theorem,
\[
\begin{aligned}
m^-(q_j)&=\dim\operatorname{ran}\mathbf1_{(-\infty,0)}(J_{j,D}),\\
m^-(q)&=\dim\operatorname{ran}\mathbf1_{(-\infty,0)}(J).
\end{aligned}
\]
For $J_{j,D}$
this dimension is finite by compactness of the embedding
$H_0^1(I_j)\hookrightarrow L^2(I_j)$. For $J$ the finiteness
follows from \cref{lem:tail-coercivity}.

\subsection{Regular splitting points and matching matrices}
Let $s$ be an interior point of $I$. Under the additional
Dirichlet condition $u(s)=0$, the index form on $H_0^1(I)$
splits into the direct sum of the index forms on the two
subintervals. 

Integrating by parts in \eqref{eq:index-form},
we obtain
\begin{equation}\label{eq:green}
 q_{[a,b]}[\xi,\eta]
 =\int_a^b\langle \mathcal J\xi,\eta\rangle dt
   +\langle p_\xi(b),\eta(b)\rangle
   -\langle p_\xi(a),\eta(a)\rangle,
\end{equation}
for $\xi,\eta\in H^1([a,b])$ with $p_\xi\in H^1([a,b])$.

\begin{definition}[Regular splitting point]\label[definition]{def:half-dirichlet}
Let $J_{-,D}(s)$ and $J_{+,D}(s)$ be the Dirichlet restrictions
of $J$ to $(-\infty,s]$ and $[s,\infty)$, respectively. We call
$s$ regular if
\[
 \ker J_{-,D}(s)=\ker J_{+,D}(s)=\{0\}.
\]
Equivalently, on either half-line the only $H^1$ solution of
$\mathcal Ju=0$ with $u(s)=0$ is the zero solution.
\end{definition}
Fix a regular splitting point and translate it to $0$.
For all sufficiently large $j$, we have $a_j<0<b_j$. Put
\[
 I_{j,-}=[a_j,0],\quad I_{j,+}=[0,b_j],\qquad
 I_-=(-\infty,0],\quad I_+=[0,\infty).
\]
For $z\in\R^n$, let $\xi_j^-(z)$ and $\xi_j^+(z)$ be the
solutions on $I_{j,-}$ and $I_{j,+}$, respectively, of
\begin{equation}\label{eq:finite-matching-problems}
\begin{aligned}
 \mathcal J_j\xi_j^-(z)&=0,\quad
 \xi_j^-(z)(a_j)=0,\quad \xi_j^-(z)(0)=z,\\
 \mathcal J_j\xi_j^+(z)&=0,\quad
 \xi_j^+(z)(0)=z,\quad \xi_j^+(z)(b_j)=0.
\end{aligned}
\end{equation}
Similarly, let $\xi^-(z)$ and $\xi^+(z)$ solve
\begin{equation}\label{eq:limiting-matching-problems}
\begin{aligned}
 \mathcal J\xi^-(z)&=0\text{ on }I_-,\quad
 \xi^-(z)(0)=z,\quad \xi^-(z)\in H^1(I_-),\\
 \mathcal J\xi^+(z)&=0\text{ on }I_+,\quad
 \xi^+(z)(0)=z,\quad \xi^+(z)\in H^1(I_+).
\end{aligned}
\end{equation}
Define
\[
 \Xi_j(z)(t)=
 \begin{cases}
  \xi_j^-(z)(t),&t\in I_{j,-},\\
  \xi_j^+(z)(t),&t\in I_{j,+},
 \end{cases}
 \qquad
 \Xi_0(z)(t)=
 \begin{cases}
  \xi^-(z)(t),&t\in I_-,\\
  \xi^+(z)(t),&t\in I_+.
 \end{cases}
\]
Since all four traces at $0$ equal $z$, we have
\[
 \Xi_j(z)\in H_0^1(I_j),\qquad
 \Xi_0(z)\in H^1(\R).
\]

Applying \eqref{eq:green} on each side of $0$, we obtain
\begin{equation}\label{eq:matching-form}
\begin{aligned}
 q_j[\Xi_j(z)]
 &=\langle p_{j,\xi_j^-(z)}(0),z\rangle
   -\langle p_{j,\xi_j^+(z)}(0),z\rangle,\\
 q[\Xi_0(z)]
 &=\langle p_{\xi^-(z)}(0),z\rangle
   -\langle p_{\xi^+(z)}(0),z\rangle.
\end{aligned}
\end{equation}
The boundary terms at $a_j$ and $b_j$ vanish by
\eqref{eq:finite-matching-problems}. On each half-line,
the field and its momentum belong to $H^1$ and hence
tend to zero at infinity.

By linearity and uniqueness
(see Section~\ref{subsec:boundary-momenta}), we define
the matrices $N_j^\pm,N_0^u,N_0^s$ by
\begin{equation}\label{eq:matching-momenta}
 N_j^\pm z=p_{j,\xi_j^\pm(z)}(0),\qquad
 N_0^uz=p_{\xi^-(z)}(0),\qquad
 N_0^sz=p_{\xi^+(z)}(0).
\end{equation}
Put
\begin{equation}\label{eq:matching-matrix}
 D_j=N_j^--N_j^+,\qquad D_0=N_0^u-N_0^s.
\end{equation}
Then \eqref{eq:matching-form} becomes
\begin{equation}\label{eq:matching-quadratic}
\begin{aligned}
 q_j[\Xi_j(z)]&=\langle D_jz,z\rangle,\\
 q[\Xi_0(z)]&=\langle D_0z,z\rangle.
\end{aligned}
\end{equation}

For a real symmetric matrix $D$, we denote by $n_-(D)$
the number of negative eigenvalues of $D$, counted with
multiplicity.
\begin{theorem}[Index formula]\label{thm:operator-comparison}
Under \cref{ass:operator-family}, regular splitting points exist.
Take any such point as $0$. The matrices $D_0$ and $D_j$
are symmetric whenever defined, and $D_j\to D_0$ as $j\to\infty$.
For all sufficiently large $j$,
\begin{equation}\label{eq:operator-index-comparison}
\begin{aligned}
 \mathfrak b_j&:=m^-(q_j)-m^-(q)=n_-(D_j)-n_-(D_0),\\
 0&\le\mathfrak b_j,\qquad
 \mathfrak b_j+\dim\ker J_{j,D}\le\dim\ker J.
\end{aligned}
\end{equation}
Evaluation at $0$ gives isomorphisms
\[
\ker J\simeq\ker D_0,\qquad \ker J_{j,D}\simeq\ker D_j.
\]
\end{theorem}

\section{Proof of \cref{thm:operator-comparison}}\label{sec:intrinsic}

In the proof of \cref{thm:operator-comparison} we shall compare
the Dirichlet indices on the two sides of a regular splitting point.
The choice of this point ensures that zero is not an eigenvalue
of either half-line problem. We first show that, in this case,
the number of negative eigenvalues is unchanged when we pass
to the corresponding finite intervals.

\subsection{Coercivity at infinity and finiteness of the Morse index}
Consider the two constant systems obtained by taking the limits
of $P,Q,R$ at $\pm\infty$ in \cref{ass:operator-family}(iii).
On an interval $I$ their index forms are given by
\[
 q_{\pm,I}^0[u]=\int_I\left(\dot u^{\mathsf T}P_\pm \dot u
       +2\dot u^{\mathsf T}Q_\pm u+u^{\mathsf T}R_\pm u\right)dt .
\]
The corresponding Jacobi expressions are
\[
 J_\pm^0u=-P_\pm \ddot u+(Q_\pm^{\mathsf T}-Q_\pm)\dot u+R_\pm u.
\]
Write $J_{\pm,D}=J_{\pm,D}(0)$ for the two half-line
Dirichlet operators in \cref{def:half-dirichlet}.
\begin{lemma}[Tail positivity and the low spectrum]\label[lemma]{lem:tail-coercivity}
There exists a constant $c_0>0$ such that, for all $u\in H^1(\R)$,
\begin{equation}\label{eq:endpoint-fourier-bound}
 q_{\pm,\R}^0[u]\ge c_0\|u\|_{H^1(\R)}^2.
\end{equation}
Moreover, for some $\eta>0$ we have
\[
 \dim\operatorname{ran}\mathbf 1_{(-\infty,\eta)}(A)<\infty,
 \qquad A\in\{J,J_{-,D},J_{+,D}\}.
\]
Here $\mathbf 1_B(A)$ denotes the spectral projection of $A$ on $B$.
The last assertion holds for any fixed splitting point.
\end{lemma}
\begin{proof}
We prove \eqref{eq:endpoint-fourier-bound} for either of the
constant systems and omit the subscript $\pm$. The Fourier
symbol of $J^0$ is
\[
 M(\rho)=\rho^2P+i\rho(Q^{\mathsf T}-Q)+R .
\]
Suppose that $M(\rho)x=0$ for some $\rho\in\R$ and
$0\ne x\in\mathbb C^n$. Substituting $((i\rho P+Q)x,x)$ in
\eqref{eq:linearized}, we see that it is an eigenvector of
the limiting matrix in \eqref{eq:asymptotic-systems} with eigenvalue
$i\rho$. This contradicts hyperbolicity. Hence $M(\rho)$ is
invertible for all $\rho\in\R$.

Since $M(\rho)/(1+\rho^2)$ is Hermitian and tends to $P>0$ as
$|\rho|\to\infty$, its least eigenvalue is positive for large
$|\rho|$. By continuity it is positive everywhere and has a positive
lower bound. Taking the smaller of the two bounds at the two ends
as $c_0$, we obtain by Plancherel's identity for the unitary
Fourier transform
\[
 q^0_\R[u]=\int_\R \widehat u(\rho)^*M(\rho)\widehat u(\rho)\,d\rho
   \ge c_0\int_\R (1+\rho^2)|\widehat u(\rho)|^2\,d\rho
   =c_0\|u\|_{H^1}^2 .
\]

We now apply this estimate to the form with variable coefficients.
Let $K_-=(-\infty,-T]$ and $K_+=[T,\infty)$. By
\cref{ass:operator-family}(iii) we may choose $T>0$ so large that
\[
 \|P-P_\pm\|_{\infty,K_\pm}+
 \|Q-Q_\pm\|_{\infty,K_\pm}+
 \|R-R_\pm\|_{\infty,K_\pm}<c_0/4 .
\]
For $u\in H_0^1(K_\pm)$, the inequality
$2|\dot u|\,|u|\le|\dot u|^2+|u|^2$ gives
\[
 |q_{K_\pm}[u]-q^0_{\pm,K_\pm}[u]|
 \le (c_0/2)\|u\|_{H^1(K_\pm)}^2 .
\]
The zero extension of $u$ belongs to $H^1(\R)$. Applying
\eqref{eq:endpoint-fourier-bound} to this extension, we have
$q_{K_\pm}[u]\ge(c_0/2)\|u\|_{H^1(K_\pm)}^2$.

Fix $0<\eta<c_0/2$. The conditions $u(-T)=u(T)=0$ define a
subspace of codimension $2n$ in $H^1(\R)$. On this subspace
$q-\eta\|\cdot\|_2^2$ is the direct sum of three Dirichlet forms,
of which the two on $K_\pm$ are positive. Since restriction to
this subspace decreases the index by at most $2n$, we have
\[
 m^-(q-\eta\|\cdot\|_2^2)
 \le 2n+m^-\bigl((q_{[-T,T]}-\eta\|\cdot\|_2^2)
              \big|_{H_0^1([-T,T])}\bigr)<\infty .
\]
The last index is finite by compactness of the resolvent of the
Dirichlet operator on $[-T,T]$. By the spectral theorem the index
on the left is $\dim\operatorname{ran}\mathbf 1_{(-\infty,\eta)}(J)$.
On either half-line the same proof requires only one additional
Dirichlet condition, at $-T$ or $T$, of codimension $n$.
\end{proof}

\subsection{Counting eigenvalues on expanding intervals}
For any of the three pairs
\[
 (A_j,A)\in\{(J_{j,D},J),\ (J_{j,-,D},J_{-,D}),\
                    (J_{j,+,D},J_{+,D})\},
\]
denote the corresponding intervals by $K_j,K$ and put
\[
 N_j(\mu)=\dim\operatorname{ran}\mathbf 1_{(-\infty,\mu)}(A_j),
 \qquad N(\mu)=\dim\operatorname{ran}\mathbf 1_{(-\infty,\mu)}(A).
\]
Let $J_{j,\pm,D}$ denote the Dirichlet restrictions
of $J_{j,D}$ to $I_{j,\pm}$.
\begin{lemma}\label[lemma]{lem:spectral-stability}
Let $\eta$ be as in \cref{lem:tail-coercivity}. For each
$\mu<\eta$ with $\mu\notin\sigma(A)$, we have $N_j(\mu)=N(\mu)$
for all sufficiently large $j$. In particular, if $d=\dim\ker A$,
then exactly $d$ eigenvalues of $A_j$ converge to zero, counted
with multiplicity. If $d=0$, there exists $\varepsilon>0$ such that
\[
 N_j(0)=N(0),\qquad
 \sigma(A_j)\cap[-\varepsilon,\varepsilon]=\varnothing
 \quad\text{for all large }j.
\]
\end{lemma}
\begin{proof}
By the variational principle \cite[Theorem~4.14]{Teschl2014},
\[
 N(\mu)=\max\{\dim V:V\subset H_0^1(K),\
   q_K[u]<\mu\|u\|_2^2\text{ for every }0\ne u\in V\},
\]
where $V$ ranges over linear subspaces. The same characterization
holds for $N_j(\mu)$.

We first prove the upper bound for $N_j(\mu)$. For
$u\in H_0^1(K_j)$ we denote its zero extension to $K$ by the same
letter. It follows from \eqref{eq:uniform-coefficient-comparison}
and \eqref{eq:shifted-form-equivalence} that
\[
 |q_{j,K_j}[u]-q_K[u]|
  \le 2\varepsilon_j\|u\|_{H^1(K)}^2
  \le \theta_j(q_K[u]+c\|u\|_2^2),\qquad
  \theta_j=2\varepsilon_j/c_1\to0 .
\]
Let $V_j$ be a subspace of dimension $N_j(\mu)$ on which
$q_{j,K_j}[u]<\mu\|u\|_2^2$ for $u\ne0$. For $\theta_j<1$ and
$0\ne u\in V_j$ the above inequality gives
\[
 q_K[u]<\mu_j\|u\|_2^2,\qquad
 \mu_j=\frac{\mu+c}{1-\theta_j}-c .
\]
Since $\mu_j\to\mu$ and $\mu\notin\sigma(A)$, the interval
between $\mu$ and $\mu_j$ is disjoint from $\sigma(A)$ for all
large $j$. Hence $N_j(\mu)\le N(\mu_j)=N(\mu)$.

To prove the opposite inequality, we may assume $N(\mu)>0$.
By \cref{lem:tail-coercivity}, the space
$V=\operatorname{ran}\mathbf 1_{(-\infty,\mu)}(A)$ is finite
dimensional. On its $L^2$ unit sphere the continuous function
$\mu\|u\|_2^2-q_K[u]$ has a strictly positive minimum.
Approximating a basis of $V$ in $H^1(K)$ by smooth fields with
compact support in the interior of $K$, we obtain a space of
the same dimension on whose unit sphere this minimum is still
positive. For large $j$ all these supports lie in $K_j$.
On this fixed finite-dimensional space the preceding estimate
gives uniform convergence of $q_{j,K_j}$ to $q_K$ on the unit
sphere. Consequently $N_j(\mu)\ge N(\mu)$.

Since the spectrum of $A$ below $\eta$ consists of finitely many
eigenvalues, we can choose $0<\delta<\eta$ such that
$\sigma(A)\cap[-\delta,\delta]\subset\{0\}$. Applying the equality
just proved at $\mu=-\delta$ and $\mu=\delta$, we obtain
\[
 N_j(\delta)-N_j(-\delta)=N(\delta)-N(-\delta)=d
\]
for all large $j$. Replacing $\delta$ by any smaller positive
number gives the same count for all sufficiently large $j$.
Hence the $d$ eigenvalues in $[-\delta,\delta)$ converge to zero.
If $d=0$, this interval is free of spectrum for large $j$, and
we may take $\varepsilon=\delta/2$. In this case
$N_j(0)=N_j(-\delta)=N(-\delta)=N(0)$.
\end{proof}

\subsection{Stable and unstable subspaces of the limiting systems}
When $\ker J\ne\{0\}$, \cref{lem:spectral-stability} gives the
number of eigenvalues approaching zero but leaves their signs
undetermined. To apply the lemma at $\mu=0$ on each side of the
cut, we seek a point at which both half-line Dirichlet problems
have trivial kernel. We express this condition in terms of the
stable and unstable spaces of \eqref{eq:linearized}.

In the coordinates $Z=(p,u)$ of \eqref{eq:linearized}, set
\begin{equation}\label{eq:LD}
 \mathbb J=\begin{pmatrix}0&-I\\ I&0\end{pmatrix},\qquad
 \omega(Z_1,Z_2)=\langle\mathbb JZ_1,Z_2\rangle,\qquad
 L_D=\R^n\times\{0\}.
\end{equation}
Thus $Z(t)=(p(t),u(t))\in L_D$ if and only if $u(t)=0$.
Recall that a subspace is Lagrangian if it has dimension $n$
and $\omega$ vanishes on it. For a Lagrangian subspace transverse
to $L_D$, projection onto the position coordinate is an isomorphism.
It follows that the subspace has the form $\{(Gz,z):z\in\R^n\}$.
The matrix $G$ is symmetric, since for all $z,y\in\R^n$,
\[
 \omega((Gz,z),(Gy,y))=y^{\mathsf T}(G-G^{\mathsf T})z .
\]

Let $\Phi(t,s)$ be the evolution operator of \eqref{eq:linearized},
so that $Z(t)=\Phi(t,s)Z(s)$. By direct calculation,
$\mathscr A^{\mathsf T}\mathbb J+\mathbb J\mathscr A=0$.
Differentiating $\omega(Z_1(t),Z_2(t))$ along two solutions shows
that this pairing is constant. In particular, $\Phi(t,s)$ preserves
$\omega$.

For a constant hyperbolic matrix $\mathscr A$ of the form in
\eqref{eq:linearized}, let
\[
 \begin{aligned}
 V^s(\mathscr A)&=\{z\in\R^{2n}:e^{t\mathscr A}z\to0
    \text{ as }t\to+\infty\},\\
 V^u(\mathscr A)&=\{z\in\R^{2n}:e^{t\mathscr A}z\to0
 \text{ as }t\to-\infty\}.
 \end{aligned}
\]
Since $\mathscr A$ is similar to $-\mathscr A^{\mathsf T}$,
its spectrum is symmetric about the origin. Hyperbolicity then
implies that each of the two spaces has dimension $n$. The
symplectic pairing of two solutions decaying at the same end is
constant and tends to zero. Hence both spaces are Lagrangian.
The following lemma allows us to prescribe the position of such
a solution at $t=0$.

\begin{lemma}[Boundary momenta for a constant system]\label[lemma]{lem:slopes}
For $\varepsilon\in\{-,+\}$ and $\sigma\in\{s,u\}$ there is a
symmetric matrix $G_\varepsilon^\sigma$ such that
\[
 V^\sigma(\mathscr A_\varepsilon)
  =\{(G_\varepsilon^\sigma z,z):z\in\R^n\}.
\]
\end{lemma}
\begin{proof}
It suffices to prove that both spaces are transverse to $L_D$.
Fix $\varepsilon\in\{-,+\}$ and write $q^0$ for the corresponding
constant form. Let $u$ solve $J^0_\varepsilon u=0$ with
$(p_u(0),u(0))\in V^s(\mathscr A_\varepsilon)\cap L_D$.
Then $u(0)=0$, and $u$ and $p_u$ decay exponentially at $+\infty$.
Applying Green's identity on $[0,T]$ and letting $T\to\infty$,
we obtain $q^0_{[0,\infty)}[u]=0$. Since the zero extension of $u$
belongs to $H^1(\R)$, \eqref{eq:endpoint-fourier-bound} gives $u=0$.
This proves $V^s(\mathscr A_\varepsilon)\cap L_D=\{0\}$.
Applying the same argument on $(-\infty,0]$ gives
$V^u(\mathscr A_\varepsilon)\cap L_D=\{0\}$, as required.
\end{proof}

\subsection{Choice of the splitting point}
\label{subsec:boundary-momenta}

For $s\in\R$, put
\[
 \mu_\pm(s)=m^-(J_{\pm,D}(s)),\qquad
 d_\pm(s)=\dim\ker J_{\pm,D}(s).
\]
We claim that, for $s<t$,
\begin{equation}\label{eq:dirichlet-monotonicity}
\begin{aligned}
 \mu_-(s)+d_-(s)&\leq\mu_-(t)\leq m^-(q),\\
 \mu_+(t)+d_+(t)&\leq\mu_+(s)\leq m^-(q).
\end{aligned}
\end{equation}

We prove the first inequality. Let $F$ be the nonpositive
spectral subspace of $J_{-,D}(s)$. Extending each element
of $F$ by zero on $[s,t]$, we regard $F$ as a subspace of
$H_0^1((-\infty,t])$.

Let $\Pi_t^-$ be the orthogonal projection onto the negative
spectral subspace of $J_{-,D}(t)$. If $u\in F$ and
$\Pi_t^-u=0$, then
\[
 0\leq q_{(-\infty,t]}[u]
    =q_{(-\infty,s]}[u]\leq0.
\]
By the spectral theorem, $u\in\ker J_{-,D}(t)$.
Since $u$ vanishes on $[s,t]$, the uniqueness of solutions
of \eqref{eq:linearized} implies that $u=0$.
Thus $\Pi_t^-|_F$ is injective and
\[
 \mu_-(s)+d_-(s)=\dim F\leq\mu_-(t).
\]
Extending the negative spectral subspace of $J_{-,D}(t)$
by zero to $\R$, we obtain $\mu_-(t)\leq m^-(q)$.
The second inequality in \eqref{eq:dirichlet-monotonicity}
follows in the same way.

Since $m^-(q)<\infty$ by \cref{lem:tail-coercivity},
\eqref{eq:dirichlet-monotonicity} implies that
$d_-(s)+d_+(s)>0$ at only finitely many points.
We choose a regular splitting point and translate it to $0$.
Thus
\begin{equation}\label{eq:split-transversality}
 \ker J_{-,D}=\ker J_{+,D}=\{0\}.
\end{equation}

We next consider the finite intervals. For $A=J_{\pm,D}$ and
$A_j=J_{j,\pm,D}$, denote the indices by $m_\pm^-=N(0)$ and
$m_{j,\pm}^-=N_j(0)$, respectively. By \eqref{eq:split-transversality},
$\ker A=\{0\}$ on either half-line. Applying \cref{lem:spectral-stability} to the pairs
$(J_{j,-,D},J_{-,D})$ and $(J_{j,+,D},J_{+,D})$,
we obtain, for all sufficiently large $j$,
\begin{equation}\label{eq:half-stability}
 m_{j,-}^-=m_-^-,\qquad m_{j,+}^-=m_+^-.
\end{equation}
Moreover, there exists $\varepsilon>0$ such that
\begin{equation}\label{eq:half-spectral-gap}
 \sigma(J_{j,\pm,D})\cap[-\varepsilon,\varepsilon]
 =\varnothing.
\end{equation}

\subsection{Convergence of the Dirichlet-to-Neumann maps}
In the Dirichlet problem the outer boundary values vanish, and
the momentum jump at the cut is given by $D_jz$. In the proof of
\eqref{eq:intro-bound} we shall apply the same calculation to the
velocity field of $\widehat\gamma_j$. By \eqref{eq:endpoint-velocities}
this field is nonzero at both endpoints. We therefore allow
arbitrary values $e=(e_-,e_+)\in\R^{2n}$ at the endpoints and
$z\in\R^n$ at the cut, and consider the problem
\[
 \mathcal J_j u=0\quad\text{on }(a_j,0)\cup(0,b_j),\qquad
 u(a_j)=e_-,\quad u(0)=z,\quad u(b_j)=e_+.
\]
On each side of the cut let $p=P_j\dot u+Q_ju$. The momentum
may have different one-sided limits at $0$. We write the map
from the prescribed values to the jump and the two outward
momenta in block form as
\begin{equation}\label{eq:joint-map}
 \mathcal M_j\binom{z}{e}
 =
 \begin{pmatrix}p(0^-)-p(0^+)\\-p(a_j)\\p(b_j)\end{pmatrix},
 \qquad
 \mathcal M_j=
 \begin{pmatrix}D_j&E_j^{\mathsf T}\\ E_j&H_j\end{pmatrix}.
\end{equation}

\begin{proposition}\label[proposition]{prop:DtN-convergence}
Suppose that $0$ is a regular splitting point. For all sufficiently
large $j$ the above problem has a unique solution $u\in H^1(I_j)$
for every $(z,e)$. Moreover, $\mathcal M_j$ is symmetric and
\begin{equation}\label{eq:joint-limit}
 D_j\to D_0,\qquad E_j\to0,\qquad
 H_j\to\operatorname{diag}(-G_-^s,G_+^u).
\end{equation}
\end{proposition}
\begin{proof}
On each of the intervals $[l,r]=I_{j,\pm}$ the map
$(p(l),u(l))\mapsto(u(l),u(r))$ is linear from $\R^{2n}$ to
$\R^{2n}$. By \eqref{eq:half-spectral-gap} its kernel is trivial.
Thus the two prescribed positions determine a unique solution.
The two solutions agree in position at $0$ and together define
a field in $H^1(I_j)$.

Let $u,\widetilde u$ correspond to the data $(z,e)$ and
$(\widetilde z,\widetilde e)$, respectively. Applying Green's
identity on both intervals and adding, we obtain
\[
 \langle\mathcal M_j(z,e),(\widetilde z,\widetilde e)\rangle
       = q_{j,I_j}[u,\widetilde u] .
\]
The symmetry of the form implies that of $\mathcal M_j$.
For $e=0$ the first component is $D_jz$ by \eqref{eq:matching-matrix}.

To prove \eqref{eq:joint-limit}, we first estimate the solution
independently of the lengths of the two intervals. On
$K=I_{j,\pm}$ write $u=h+f$, where $f$ agrees with $u$ at
the endpoints, interpolates linearly to zero over a unit interval
at either end and vanishes in between. This is possible for all
large $j$. Then $h\in H_0^1(K)$ and
$\|f\|_{H^1(K)}\le C(|z|+|e|)$.

The Dirichlet form on $K$ may be indefinite. To estimate $h$,
we reverse the sign of its component in the negative spectral
subspace. More precisely, in an orthonormal eigenbasis $(\psi_l)$
of the Dirichlet operator on $K$, write
\[
 h=\sum_l h_l\psi_l,\qquad
 g=\sum_l\operatorname{sign}(\lambda_l)h_l\psi_l,\qquad
 J_{j,\pm,D}\psi_l=\lambda_l\psi_l .
\]
By \eqref{eq:half-spectral-gap}, $|\lambda_l|\ge\varepsilon$
for every $l$. Thus $g$ and $h$ have the same shifted form norm,
whose square is $\sum_l(\lambda_l+c)|h_l|^2$. It follows from
\eqref{eq:shifted-form-equivalence} that $g\in H_0^1(K)$ and
$\|g\|_{H^1}\le C\|h\|_{H^1}$. Moreover,
$\lambda_l+c\le(1+c/\varepsilon)|\lambda_l|$.
Testing the Jacobi equation for $u=h+f$ against $g$, we obtain
\[
 C^{-1}\|h\|_{H^1}^2
 \le\sum_l|\lambda_l|\,|h_l|^2
 =q_{j,K}[h,g]=-q_{j,K}[f,g]
 \le C\|f\|_{H^1}\|h\|_{H^1}.
\]
Hence $\|h\|_{H^1(K)}\le C\|f\|_{H^1(K)}$. Combining this
inequality with $p=P_j\dot u+Q_ju$, $\dot p=Q_j^{\mathsf T}\dot u+R_ju$
and the uniform coefficient bounds, we obtain
\begin{equation}\label{eq:phase-estimate}
 \|u\|_{H^1(K)}+\|p\|_{H^1(K)}\le C(|z|+|e|).
\end{equation}

Fix the data $(z,e)$. We first determine the limiting momenta at
the cut. By \eqref{eq:phase-estimate} and a diagonal argument,
a subsequence of $(p,u)$ converges weakly in $H^1$ on $[-R,0]$
and $[0,R]$ separately for every $R>0$. The bound in
\eqref{eq:phase-estimate} is independent of $R$, so each limit
belongs to $H^1$ on its entire half-line. The uniform convergence
of the coefficients allows us to pass to the limit in the
first-order system and obtain \eqref{eq:linearized}.

Since evaluation at an endpoint is continuous on $H^1$ of a
bounded interval, the one-sided traces of both $u$ and $p$
converge. The limiting positions at $0$ equal $z$. By uniqueness
in \eqref{eq:limiting-matching-problems} we have
\[
 p(0^-)\to N_0^uz,\qquad p(0^+)\to N_0^sz.
\]

We next translate the outer endpoints to the origin, using $t-a_j$
on the left and $t-b_j$ on the right. By
\eqref{eq:uniform-coefficient-comparison} and
\cref{ass:operator-family}(iii), the translated coefficients
converge uniformly on compact subintervals of $[0,\infty)$ and
$(-\infty,0]$ to $(P_-,Q_-,R_-)$ and $(P_+,Q_+,R_+)$,
respectively. Applying the same argument to the translated fields
gives $H^1$ solutions of the two constant systems with positions
$e_-$ and $e_+$ at the origin. The first solution decays as time
tends to $+\infty$ and the second as time tends to $-\infty$.
It follows from \cref{lem:slopes} that
\[
 p(a_j)\to G_-^se_-,\qquad p(b_j)\to G_+^ue_+.
\]
Every subsequence has a further subsequence with these same four
limits. Thus the momenta converge for the full sequence.
In particular, the limiting jump depends only on $z$, whereas
the limiting outer momenta depend only on $e$. Evaluating
\eqref{eq:joint-map} on a basis of the space of boundary data
now gives \eqref{eq:joint-limit}.
\end{proof}

\subsection{Splitting the index form}\label{sec4:1}
\begin{proof}[Proof of \cref{thm:operator-comparison}]
The existence of a regular splitting point follows from
Section~\ref{subsec:boundary-momenta}, and the symmetry and
convergence of the matrices follow from \cref{prop:DtN-convergence}.
To compare the indices, let $\xi\in H_0^1(I_j)$ and $z=\xi(0)$.
Subtracting the piecewise Jacobi field with value $z$ at $0$ gives
the unique decomposition
\[
 \xi=h+\Xi_j(z),\qquad h(0)=0 .
\]
Since $h$ vanishes at both ends of each half-interval,
the Jacobi equation gives $q_j[h,\Xi_j(z)]=0$.
By \eqref{eq:matching-quadratic}, we obtain
\[
 q_j[\xi]=q_{j,I_{j,-}}[h]+q_{j,I_{j,+}}[h]
          +\langle D_jz,z\rangle.
\]
Conversely, the two restrictions of $h$ can be prescribed
independently in $H_0^1(I_{j,-})$ and $H_0^1(I_{j,+})$, and
$z$ can be any vector in $\R^n$. We thus have an orthogonal direct
sum with respect to the index form. On $\R$ the same decomposition
holds with $\Xi_0(z)$ in place of $\Xi_j(z)$, since the boundary
terms at infinity vanish. By additivity of the index we obtain
\begin{align}
 m^-(q_j)&=m_{j,-}^-+m_{j,+}^-+n_-(D_j),
 \label{eq:finite-splitting}\\
 m^-(q)&=m_-^-+m_+^-+n_-(D_0).
 \label{eq:infinite-splitting}
\end{align}
By \eqref{eq:split-transversality} and \eqref{eq:half-spectral-gap},
the two half-line forms and the two half-interval forms have
trivial kernels. Hence the kernels of the full forms consist
precisely of $\Xi_0(z)$ with $z\in\ker D_0$ and $\Xi_j(z)$ with
$z\in\ker D_j$, respectively. Evaluation at the cut gives
$\ker J_{j,D}\simeq\ker D_j$ and $\ker J\simeq\ker D_0$.

Subtracting \eqref{eq:infinite-splitting} from
\eqref{eq:finite-splitting} and using \eqref{eq:half-stability}
to cancel the two pairs of Dirichlet indices, we obtain
\[
 m^-(q_j)-m^-(q)=n_-(D_j)-n_-(D_0).
\]
By \cref{prop:DtN-convergence}, $D_j\to D_0$. For all large $j$
the eigenvalues of $D_j$ converging to nonzero eigenvalues of
$D_0$ have the same signs as their limits. Of the $\dim\ker D_0$
remaining eigenvalues, exactly $\dim\ker D_j$ vanish. Hence
\[
 0\le n_-(D_j)-n_-(D_0)
    \le \dim\ker D_0-\dim\ker D_j.
\]
Together with the kernel isomorphisms, this proves
\eqref{eq:operator-index-comparison}.
\end{proof}

\begin{remark}
The decomposition \eqref{eq:finite-splitting} is related to the
Dirichlet-to-Neumann formula of Cox, Jones and Marzuola
\cite[Corollary~1]{CoxJonesMarzuola2017}.
For a fixed interval, Hu, Wu and Yang~\cite[Theorem~1.1]{HWY2020}
express the change of the Morse index under a change of boundary
conditions in terms of a triple index. In \eqref{eq:finite-splitting}
the term $n_-(D_j)$ is the increase in the index when the condition
$\xi(0)=0$ is replaced by equality of the two traces at $0$.

To express this term as a triple index, let
$\Lambda_A=\{(Az,z):z\in\R^n\}$ and define $\Lambda_B$ similarly,
where $A,B$ are symmetric. Both graphs are transverse to $L_D$.
Since $(Az,z)=(Bz,z)+((A-B)z,0)$, the convention of
\cite[Lemma~3.13]{zhou_hormander_2018} gives
\[
 \iota(\Lambda_A,\Lambda_B,L_D)=n_+(\mathcal Q)=n_-(A-B),
 \quad \mathcal Q[z]=\omega((Az,z),((A-B)z,0))
                   =-z^{\mathsf T}(A-B)z .
\]
Applying this identity to the graphs in \eqref{eq:finite-planes}
and \eqref{eq:split-slopes}, we obtain
\[
 \mathfrak b_j=\iota(\Lambda_j^-,\Lambda_j^+,L_D)
             -\iota(E^u(0),E^s(0),L_D).
\]
\end{remark}

\section{Morse indices in the graph limit}\label{sec:approximation}

\subsection{The eigenvalues approaching zero}
Let $w$ and $\widehat\gamma_j$ be as in \cref{thm:graph-limit}.
By \cref{prop:lower}, each negative subspace of finite dimension
for the limiting form gives a negative subspace of the same
dimension for all large $j$. We now estimate the difference
$m_D^-(\gamma_j)-m^-(w)$.

\begin{assumption}[Hyperbolic endpoints]\label[assumption]{ass:hyperbolic-ends}
The equilibria $(x^\pm,L_v(x^\pm,0))$ of the Hamiltonian system
are hyperbolic, i.e., the spectra of their linearizations do not
intersect $i\R$.
\end{assumption}

Denote by $J_w$ the Jacobi operator along $w$ and by $J_{j,D}$
the Dirichlet Jacobi operator along $\widehat\gamma_j$. As in
the introduction, we write
\[
 \mathfrak b_j=m_D^-(\gamma_j)-m^-(w),\qquad
 \nu(w)=\dim\ker J_w,\qquad d_j=\dim\ker J_{j,D}.
\]
The following theorem gives a formula for $\mathfrak b_j$ in
terms of the matrices in \eqref{eq:matching-matrix}.

\begin{theorem}\label{thm:dirichlet-approximation}
Suppose that \cref{ass:H,ass:hyperbolic-ends} hold and that
$\phi_*$ satisfies \eqref{eq:single-contact-main}. Let $0$ be
a regular splitting point for $J_w$ after a translation of time.
Then $D_j\to D_0$ and for all sufficiently large $j$ in the
subsequence of \cref{thm:graph-limit}, we have
\begin{align}
 m_D^-(\gamma_j)-m^-(w)
   &=\mathfrak b_j=n_-(D_j)-n_-(D_0),\label{eq:boundary-approximation}\\
 0\le\mathfrak b_j&\le\nu(w)-\dim\ker J_{j,D}.\label{eq:boundary-count}
\end{align}
Moreover, evaluation at $0$ gives the isomorphisms
\[
 \ker J_w\simeq\ker D_0,\qquad \ker J_{j,D}\simeq\ker D_j .
\]
\end{theorem}
\begin{proof}
We verify the conditions of \cref{ass:operator-family} for the
coefficients in \eqref{eq:lagrangian-coefficients}. The positions
and velocities of $\widehat\gamma_j$ and $w$ lie in a common compact
set. On this set $L_{vv},L_{vx},L_{xx}$ are uniformly bounded and
$L_{vv}$ has a uniform positive lower bound. By the uniform
continuity of $D^2L$ and \eqref{eq:phase-uniform}, we obtain
\eqref{eq:uniform-coefficient-comparison}. By \eqref{eq:connection},
\[
 (P(t),Q(t),R(t))\longrightarrow
 (P_\pm,Q_\pm,R_\pm):=(L_{vv},L_{vx},L_{xx})(x^\pm,0)
 \quad\text{as } t\to\pm\infty .
\]
In the coordinates $(\delta p,\delta x)$ the linearizations of
the Hamiltonian system at the equilibria are precisely the
matrices $\mathscr A_\pm$ in \eqref{eq:asymptotic-systems}.
They are hyperbolic by \cref{ass:hyperbolic-ends}. A fixed
translation of time preserves the above estimates. The result
now follows from \cref{thm:operator-comparison}.
\end{proof}

We next count the eigenvalues of $J_{j,D}$ near zero. Choose
$0<\delta<\eta$ as in \cref{lem:spectral-stability} so that
$\sigma(J_w)\cap[-\delta,\delta]\subset\{0\}$. Applying the lemma
at $-\delta$ and $\delta$ gives
\[
 N_j(-\delta)=m^-(w),\qquad
 N_j(\delta)=m^-(w)+\nu(w)
\]
for all large $j$. Since $N_j(0)=m_D^-(\gamma_j)$, we obtain
\begin{equation}\label{eq:small-counts}
 \begin{aligned}
 \dim\operatorname{ran}\mathbf1_{[-\delta,0)}(J_{j,D})&=\mathfrak b_j,\\
 \dim\ker J_{j,D}&=d_j,\\
 \dim\operatorname{ran}\mathbf1_{(0,\delta)}(J_{j,D})&=
        \nu(w)-\mathfrak b_j-d_j .
 \end{aligned}
\end{equation}
Thus $\mathfrak b_j$ is the number of negative eigenvalues among
the $\nu(w)$ eigenvalues tending to zero. In particular, if
$\nu(w)=1$ and $\lambda_j$ is the only eigenvalue in
$[-\delta,\delta)$, then
\[
 m_D^-(\gamma_j)=m^-(w)+\mathbf 1_{\{\lambda_j<0\}} .
\]

\subsection{The velocity field and its endpoint values}
\label{subsec:endpoint-criterion}
We use the Jacobi field obtained by time translation to estimate
the number of positive eigenvalues in \eqref{eq:small-counts}.
Let $x$ be a solution of
\eqref{eq:EL} and put $v=\dot x$. Evaluating $P,Q,R$ along
$(x,v)$, we have
\begin{equation}\label{eq:velocity-momentum}
 p_v=P\dot v+Qv=\frac{d}{dt}L_v(x,v)=L_x(x,v),\qquad
 \dot p_v=Rv+Q^{\mathsf T}\dot v .
\end{equation}
Indeed, the first equality follows by differentiating $L_v(x,v)$
and applying \eqref{eq:EL}. Differentiating $L_x(x,v)$ gives the
second identity. By \eqref{eq:jacobi},
\[
 \mathcal J v=-\dot p_v+Q^{\mathsf T}\dot v+Rv=0 .
\]
This computation only requires $L\in C^2$. By
\cref{ass:hyperbolic-ends}, $(w,\dot w)$ converges exponentially
to $(x^\pm,0)$ as $t\to\pm\infty$. Since $L_x(x^\pm,0)=0$, both
$\dot w$ and $p_{\dot w}=L_x(w,\dot w)$ decay exponentially.
It follows from \eqref{eq:velocity-momentum} and the uniform
bound on $P^{-1}$ that their derivatives also decay exponentially.
Hence $0\ne\dot w\in\ker J_w$.

As in \cref{thm:dirichlet-approximation}, take the regular
splitting point to be $0$. Put
\[
 v_j=\dot{\widehat\gamma}_j,\qquad z_j=v_j(0),\qquad
 e_- =v_j(a_j),\quad e_+=v_j(b_j),\quad e=(e_-,e_+).
\]
By \eqref{eq:endpoint-velocities}, $e\ne0$ and $|e|\to0$.
In particular, $v_j$ does not satisfy the Dirichlet boundary
conditions. We apply \eqref{eq:joint-map} with data $(z_j,e)$.
Since the momentum $p=p_{j,v_j}$ is continuous at $0$, we have
\begin{equation}\label{eq:velocity-traces}
 D_jz_j=-E_j^{\mathsf T}e,\qquad
 E_jz_j+H_je=\binom{-p(a_j)}{p(b_j)}.
\end{equation}
Taking the scalar product of the first identity with $z_j$ and
using the second one, we obtain
\[
 \begin{aligned}
 z_j^{\mathsf T}D_jz_j
 &=-e^{\mathsf T}E_jz_j\\
 &=e^{\mathsf T}H_je+e_-^{\mathsf T}p(a_j)-e_+^{\mathsf T}p(b_j).
 \end{aligned}
\]
By \eqref{eq:velocity-momentum}, $p=L_x(\widehat\gamma_j,v_j)$.
Expanding $L_x$ at $(x^\pm,0)$ and using $L_x(x^\pm,0)=0$ gives
\[
 \begin{aligned}
 p(a_j)&=L_x(x^-,e_-)=Q_-^{\mathsf T}e_-+o(|e_-|),\\
 p(b_j)&=L_x(x^+,e_+)=Q_+^{\mathsf T}e_++o(|e_+|).
 \end{aligned}
\]
Since $e_\pm^{\mathsf T}Q_\pm^{\mathsf T}e_\pm
=e_\pm^{\mathsf T}Q_\pm^{\mathrm{sym}}e_\pm$, where
$Q_\pm^{\mathrm{sym}}=(Q_\pm+Q_\pm^{\mathsf T})/2$, it follows
from the limit of $H_j$ in \eqref{eq:joint-limit} that
\begin{equation}\label{eq:endpoint-form}
 \begin{aligned}
 z_j^{\mathsf T}D_jz_j&=B_j+o(|e|^2),\\
 B_j&=e_-^{\mathsf T}(Q_-^{\mathrm{sym}}-G_-^s)e_-
      +e_+^{\mathsf T}(G_+^u-Q_+^{\mathrm{sym}})e_+ .
 \end{aligned}
\end{equation}
Here $G_-^s$ and $G_+^u$ are given by \cref{lem:slopes}. Thus
the two matrices in $B_j$ are determined by the linearizations
at the equilibria.

\subsection{Endpoint positivity and the index bound}
To obtain a positive lower bound for $B_j/|e|^2$ independent of
the directions of $e_-$ and $e_+$, we impose the following condition.

\begin{assumption}[Endpoint positivity]\label[assumption]{ass:EP}
\begin{equation}\label{eq:EP}
 Q_-^{\mathrm{sym}} - G_-^s>0,\qquad G_+^u-Q_+^{\mathrm{sym}}>0.
\end{equation}
\end{assumption}

\begin{theorem}\label{thm:endpoint-stabilization}
Under the hypotheses of \cref{thm:dirichlet-approximation} and
\eqref{eq:EP}, at least one of the $\nu(w)$ eigenvalues of $J_{j,D}$
tending to zero is positive for all sufficiently large $j$ in the
selected subsequence. Consequently,
\begin{equation}\label{eq:EP-nullity-bound}
 0\le\mathfrak b_j,\qquad \mathfrak b_j+\dim\ker J_{j,D}\le\nu(w)-1.
\end{equation}
In particular, if $\ker J_w=\mathbb R\dot w$, then
\begin{equation}\label{eq:dirichlet-full}
 m_D^-(\gamma_j)=m^-(w),\qquad \ker J_{j,D}=\{0\}.
\end{equation}
\end{theorem}

\begin{proof}
Put $Z=\ker D_0$. Since $D_j\to D_0$, the positive eigenvalues
of $D_0$ remain positive under this perturbation. We show that
$D_j$ has at least one more positive eigenvalue than $D_0$.

With respect to $Z\oplus Z^\perp$, write
\[
 D_j=\begin{pmatrix}F_j&U_j^{\mathsf T}\\U_j&C_j\end{pmatrix}.
\]
By \cref{thm:dirichlet-approximation}, $C_j\to D_0|_{Z^\perp}$.
Since the limit is invertible, \(C_j\) is invertible for all sufficiently large \(j\). Moreover, \(C_j^{-1}\) is uniformly bounded. Let
\begin{align*}
S_j=F_j-U_j^{\mathsf T}C_j^{-1}U_j .
\end{align*}
For $z=x+y$, $x\in Z$ and $y\in Z^\perp$,
completing the square gives
\begin{equation}\label{eq:schur-evaluation}
 z^{\mathsf T}D_jz=x^{\mathsf T}S_jx+r^{\mathsf T}C_j^{-1}r,\qquad
 r=U_jx+C_jy=\Pi_{Z^\perp}D_jz,
\end{equation}
where $\Pi$ denotes orthogonal projection onto the indicated
subspace. For $Z^\perp=\{0\}$ we simply use $S_j=D_j$.
The linear change of variables $(x,y)\mapsto(x,r)$ is invertible.
By the law of inertia,
\[
 n_-(D_j)=n_-(S_j)+n_-(C_j),\qquad
 \dim\ker D_j=\dim\ker S_j .
\]
Since $n_-(C_j)=n_-(D_0)$, \cref{thm:dirichlet-approximation}
implies
\[
 n_-(S_j)=\mathfrak b_j,\qquad
 \dim\ker S_j=\dim\ker J_{j,D},\qquad
 \dim Z=\nu(w).
\]
Comparing these equalities with \eqref{eq:small-counts}, we obtain
\begin{equation}\label{eq:schur-positive-count}
 \dim\operatorname{ran}\mathbf1_{(0,\delta)}(J_{j,D})
     =\nu(w)-\mathfrak b_j-d_j=n_+(S_j).
\end{equation}
It therefore suffices to find one positive direction for $S_j$.

Since $\dot w\in\ker J_w$, evaluation at $0$ gives $\dot w(0)\in Z$.
By \eqref{eq:phase-uniform},
\[
 x_j:=\Pi_Z z_j=\Pi_Z\dot{\widehat\gamma}_j(0)
           \longrightarrow\dot w(0)\ne0 .
\]
Take $z=z_j$ in \eqref{eq:schur-evaluation}. By
\eqref{eq:velocity-traces} and \eqref{eq:joint-limit}, we have
\[
 |r|=|\Pi_{Z^\perp}D_jz_j|
     \le\|E_j\|\,|e|=o(|e|).
\]
The uniform bound on $C_j^{-1}$ gives
\[
 |r^{\mathsf T}C_j^{-1}r|\le C\|E_j\|^2|e|^2=o(|e|^2).
\]
If $Z^\perp=\{0\}$, the remainder is zero. It follows from
\eqref{eq:schur-evaluation} and \eqref{eq:endpoint-form} that
\begin{equation}\label{eq:velocity-schur}
 x_j^{\mathsf T}S_jx_j=B_j+o(|e|^2).
\end{equation}
By \eqref{eq:EP}, there is a constant $c_*>0$ such that
$B_j\ge c_*|e|^2$. Since $e\ne0$, we have
$x_j^{\mathsf T}S_jx_j>0$ for all large $j$. Thus $n_+(S_j)\ge1$.
By \eqref{eq:schur-positive-count},
\[
 \mathfrak b_j+\dim\ker J_{j,D}=\nu(w)-n_+(S_j)\le\nu(w)-1.
\]
When $\nu(w)=1$, both terms on the left vanish. This also proves
\cref{thm:main}.
\end{proof}

\begin{remark}
It suffices that $\liminf_{j\to\infty}B_j/|e|^2>0$ for the actual
endpoint velocities, by \eqref{eq:velocity-schur}. If instead
$\limsup_{j\to\infty}B_j/|e|^2<0$, the same computation gives
$\mathfrak b_j\ge1$ for large $j$. When $\nu(w)=1$, this would
give $\mathfrak b_j=1$ and $d_j=0$.
\end{remark}

Consider the mechanical Lagrangian
\begin{equation}\label{eq:mech-L}
 L(x,v)=\tfrac12|v|^2+W(x),\qquad W\in C^2(\R^n),\quad \min W=0.
\end{equation}
In this case $E^*=0$ and $\Cr(L)=W^{-1}(0)$.

\begin{corollary}\label[corollary]{cor:mechanical}
For the mechanical Lagrangian \eqref{eq:mech-L} assume
$D^2W(x^\pm)>0$. Under \cref{ass:H} and
\eqref{eq:single-contact-main}, the bound \eqref{eq:EP-nullity-bound}
holds for all large $j$ along the subsequence of
\cref{thm:graph-limit}. If $\ker J_w=\R\dot w$, then
$m_D^-(\gamma_j)=m^-(w)$ and $d_j=0$.
\end{corollary}
\begin{proof}
Here $P_\pm=I$, $Q_\pm=0$ and $R_\pm=D^2W(x^\pm)>0$.
The equation $\ddot u=R_\pm u$ is hyperbolic with
$G_\pm^u=-G_\pm^s=\sqrt{R_\pm}$. Thus \eqref{eq:EP} holds
and \cref{thm:endpoint-stabilization} applies.
\end{proof}

\subsection{Index loss and local minimality}
We consider two Lagrangians with the same family of extremals.
For the first one the index drops by one and equality holds in
\eqref{eq:EP-nullity-bound}. For the second one all the indices
are zero, but the limiting graph is not a local minimizer.

In both examples $E^*=0$ and the Lagrangian has the form
\[
 L(x,v)=\tfrac12 v^{\mathsf T}M(x)v+W(x),\qquad M(x)>0,\quad W(x)\ge0 .
\]
Write $|v|_M^2=v^{\mathsf T}Mv$. For a path $x$ on $\R$ and
a Lipschitz curve $\phi$ on $[0,1]$, we denote the action and
the abbreviated action at energy zero by
\begin{equation}\label{eq:abbrev}
 \mathcal A^*_\R(x)=\int_\R L(x,\dot x)\,dt,\qquad
 \mathcal G_*(\phi)=\int_0^1\sqrt{2W(\phi)}\,|\phi'|_{M(\phi)}\,d\alpha .
\end{equation}
The second integral is invariant under increasing
reparametrizations. Indeed, its integrand is positively
homogeneous of degree one in $\phi'$. Since
\[
 L(x,v)-\sqrt{2W(x)}\,|v|_{M(x)}
   =\tfrac12\bigl(|v|_{M(x)}-\sqrt{2W(x)}\bigr)^2,
\]
we have $\mathcal A^*_\R(x)\ge\mathcal G_*(\phi)$ whenever $x$
parametrizes $\phi$ in physical time. Equality holds along
a solution of energy zero.

\begin{example}\label{ex:index-gap-one}
For $(q,z)\in\R^2$, consider the Lagrangian
\begin{align}
 a(z)&=\frac{1+3z^2}{1+6z^2},\nonumber\\
 W(q,z)&=\tfrac12\sin^2q+\tfrac12(4-3\sin^2q)z^2,\nonumber\\
 L(q,z,v_q,v_z)&=\tfrac12a(z)v_q^2+\tfrac12v_z^2+W(q,z).
 \label{eq:euclidean-gap-L}
\end{align}
Since $1/2<a(z)\le1$ and $W\ge0$, $L$ is smooth, uniformly
convex and superlinear in the velocity. Moreover, $c_u(L)=0$
and $\Cr(L)=\{(j\pi,0):j\in\mathbb Z\}$. Since $a'(0)=0$ and
$W_z(q,0)=0$, the line $z=0$ is invariant. On this line the
Euler--Lagrange equation reduces to $\ddot q=\sin q\cos q$.

Let $\gamma_k=(q_k,0)$ be the solution of energy $k>0$ given by
\[
 \dot q_k=\sqrt{\sin^2q_k+2k},\qquad q_k(0)=\pi/2,
  \qquad q_k(-b_k)=0,\quad q_k(b_k)=\pi,
 \]
where
\[
 b_k=\int_0^{\pi/2}\frac{dq}{\sqrt{\sin^2q+2k}}
     \longrightarrow\infty\qquad\text{as } k\downarrow0 .
\]
All these solutions have the same normalized arc-length
parametrization $\phi_*(\alpha)=(\pi\alpha,0)$. The limiting
solution in physical time is $w(t)=(2\arctan(e^t),0)$.
At both equilibria $P_\pm=I$, $Q_\pm=0$ and
$R_\pm=\operatorname{diag}(1,4)$. Hence \eqref{eq:EP} holds.

Along $\gamma_k$ we have $P_k=I$ and $Q_k=0$. Since
$a''(0)=-6$, the transverse entry of $R_k$ is
\[
 \tfrac12 a''(0)\dot q_k^2+W_{zz}(q_k,0)
   =-3(\sin^2 q_k+2k)+4-3\sin^2 q_k.
\]
Thus the Jacobi operator is diagonal with entries
\[
 J_{k,\parallel}=-\partial_t^2+\cos(2q_k),\qquad
 J_{k,\perp}=-\partial_t^2+4-6\sin^2q_k-6k.
\]
Using $\ddot q_k=\sin q_k\cos q_k$ and
$\dot q_k^2=\sin^2 q_k+2k$, we have
\[
 (\sin q_k)''=\sin q_k(\cos(2q_k)-2k).
\]
Differentiating the two transverse fields in the same way gives
\[
 \begin{aligned}
 (\sin q_k\dot q_k)''
   &=(4-6\sin^2q_k-2k)\sin q_k\dot q_k,\\
 (\sin q_k\cos q_k)''
   &=(1-6\sin^2q_k-8k)\sin q_k\cos q_k .
 \end{aligned}
\]
Substituting these identities into the Jacobi operators, we obtain
\begin{align*}
 J_{k,\parallel}(\sin q_k)&=2k\sin q_k,\\
 J_{k,\perp}(\sin q_k\dot q_k)&=-4k\sin q_k\dot q_k,\\
 J_{k,\perp}(\sin q_k\cos q_k)&=(3+2k)\sin q_k\cos q_k.
\end{align*}
All three functions vanish at the endpoints. The first two are
positive in $(-b_k,b_k)$, and the third has exactly one zero
in this interval. By the Sturm oscillation theorem, $2k$ is
the first eigenvalue of $J_{k,\parallel}$, and $-4k$ and $3+2k$
are the first two eigenvalues of $J_{k,\perp}$. It follows that
\[
 m_D^-(\gamma_k)=1,\qquad \ker J_{k,D}=\{0\}\qquad(k>0).
\]
Since $\sin(2\arctan(e^t))=\operatorname{sech}t$, the two
diagonal entries of $J_w$ are
\[
 J_\parallel=-\partial_t^2+1-2\operatorname{sech}^2t,\qquad
 J_\perp=-\partial_t^2+4-6\operatorname{sech}^2t.
\]
For $A_\ell=\partial_t+\ell\tanh t$ we have
\[
 A_\ell^*A_\ell=-\partial_t^2+\ell^2-\ell(\ell+1)\operatorname{sech}^2t,
 \qquad \ker A_\ell=\R\operatorname{sech}^{\ell}t\quad(\ell=1,2).
\]
Hence $J_\parallel=A_1^*A_1$ and $J_\perp=A_2^*A_2$. We obtain
\[
 m^-(w)=0,\quad
 \ker J_w=\operatorname{span}\{(\operatorname{sech}t,0),
                       (0,\operatorname{sech}^2t)\},\quad
 \mathfrak b_k=1=\nu(w)-1.
\]

We further show that $\phi_*$ is a global minimizer of
$\mathcal G_*$. Put $f(q,z)=-\cos q/(1+z^2)$ and $s=z^2$.
For $M=\operatorname{diag}(a(z),1)$, we have
\[
 \begin{aligned}
 |\nabla f|_{M^{-1}}^2
 &=\frac{f_q^2}{a(z)}+f_z^2\\
 &=\frac{(1+6s)\sin^2 q}{(1+3s)(1+s)^2}
    +\frac{4s\cos^2 q}{(1+s)^4}\\
 &\le (1+s)\sin^2q+4s\cos^2q=2W(q,z),
 \end{aligned}
\]
where we used $(1+3s)(1+s)^3\ge1+6s$. By the Cauchy--Schwarz
inequality,
\[
 df_x(v)\le|\nabla f(x)|_{M(x)^{-1}}|v|_{M(x)}
          \le\sqrt{2W(x)}\,|v|_{M(x)}\le L(x,v).
\]
Equality holds throughout along $w$. Integrating along an arbitrary
Lipschitz curve $\phi$ joining $(0,0)$ to $(\pi,0)$, we obtain
\[
 \mathcal G_*(\phi)\ge f(\pi,0)-f(0,0)=2=\mathcal G_*(\phi_*).
\]
On the other hand, the negative eigenvalue $-4k$ excludes local
minimality of $\gamma_k$ for every $k>0$.
\end{example}

\begin{example}\label[example]{rem:zero-index}
We keep the solutions $\gamma_k=(q_k,0)$ of
\cref{ex:index-gap-one} and change the Lagrangian to
$L=\tfrac12|v|^2+\widetilde W(q,z)$, where $s=z^2$ and
\[
 \widetilde W(q,z)=\tfrac12\sin^2q\bigl((1-s-s^2)^2+s^3\bigr)
                    +2s\cos^2q .
\]
The factor in parentheses is positive for all $s\ge0$. Since
$\widetilde W(q,0)=\tfrac12\sin^2q$ and $\widetilde W_z(q,0)=0$,
the axial solutions are unchanged. So is the longitudinal Jacobi
operator. The transverse operator is now
\[
 -\partial_t^2+4-6\sin^2q_k=J_{k,\perp}+6k .
\]
By \cref{ex:index-gap-one}, the first Dirichlet eigenvalue in
each of the two components is $2k>0$. The action is $C^2$ on
the space of $H^1$ paths with prescribed endpoints on each fixed
interval. By \eqref{eq:shifted-form-equivalence}, the second
variation is coercive. Hence $\gamma_k$ is a strict $H^1$ local
minimum at its prescribed time. The limiting operator $J_w$ is
unchanged, so $m^-(w)=0$.

Write $w=(q,0)$. Since $(0,\operatorname{sech}^2t)\in\ker J_w$,
we consider the variation
\[
 w_\varepsilon(t)=(q(t),\varepsilon\operatorname{sech}^2t).
\]
The quadratic term in the action vanishes. Using
$(1-s-s^2)^2+s^3=1-2s-s^2+3s^3+s^4$ and
$\sin q(t)=\operatorname{sech}t$, we obtain
\[
 \mathcal A^*_\R(w_\varepsilon)-\mathcal A^*_\R(w)
 =-\tfrac12\varepsilon^4\int_\R\operatorname{sech}^{10}t\,dt
       +O(\varepsilon^6)<0
\]
for all sufficiently small $\varepsilon\ne0$. The curves
\[
 \phi_\varepsilon(\alpha)
 =(\pi\alpha,\varepsilon\sin^2(\pi\alpha)),\qquad 0\le\alpha\le1,
\]
parametrize the same graphs as $w_\varepsilon$ and converge to
$\phi_*$ in $C^1$. Since $|\phi_\varepsilon'|\to\pi$ uniformly,
the normalized arc-length parameters and their inverses converge
to the identity in $C^1$. Thus the normalized curves also converge
to $\phi_*$ in $C^1$. By \eqref{eq:abbrev} and the zero energy
of $w$,
\[
 \mathcal G_*(\phi_\varepsilon)\le\mathcal A^*_\R(w_\varepsilon)
 <\mathcal A^*_\R(w)=\mathcal G_*(\phi_*).
\]
This proves that $\phi_*$ is not a local minimum of
$\mathcal G_*$ even among $C^1$ curves, although
$m_D^-(\gamma_k)=m^-(w)=0$.
\end{example}

\section{Applications with fixed endpoints}\label{sec:examples}

\subsection{Stationary solutions of a reaction--diffusion equation}
Let $W\in C^3(\R^n)$ be nonnegative and let $x^-,x^+$ be two
distinct zeros of $W$ such that $D^2W(x^\pm)>0$. Consider the
reaction--diffusion equation
\begin{equation}\label{eq:gradient-flow}
 \partial_\tau u=\partial_t^2u-\nabla W(u),
\end{equation}
where $t$ is the space variable and $\tau$ denotes time.
A stationary solution $u$ satisfies $\ddot u=\nabla W(u)$.
This is the Euler--Lagrange equation for \eqref{eq:mech-L}.
The linearized equation at $u$ is
\begin{equation}\label{eq:front-linearization}
 \partial_\tau h=-J_uh,\qquad
 J_u=-\frac{d^2}{dt^2}+D^2W(u(t)).
\end{equation}
On a finite interval we prescribe the values $x^-$ and $x^+$ at
the two endpoints. Hence $h$ satisfies homogeneous Dirichlet
boundary conditions. If $J_u\phi=\lambda\phi$, then
\[
 h(\tau,t)=e^{-\lambda\tau}\phi(t)
\]
solves \eqref{eq:front-linearization}. Each negative eigenvalue
of $J_u$ thus gives a growing mode. Denote by $i_{\mathrm u}(u)$
the number of positive eigenvalues of $-J_u$, counted with
multiplicity. It follows that $i_{\mathrm u}(u)$ is the Morse
index of $u$.

\begin{corollary}[Growing modes of stationary profiles]
\label[corollary]{cor:front-stability}
Let $u_j$ be stationary solutions of \eqref{eq:gradient-flow} on
finite intervals joining $x^-$ to $x^+$. Suppose that their lengths
are uniformly bounded and that
\[
 \tfrac12|\dot u_j|^2-W(u_j)=k_j\downarrow0 .
\]
Assume that their normalized arc-length parametrizations converge
uniformly to $\phi_*$ and that $W(\phi_*(\alpha))>0$ for
$0<\alpha<1$. Let $w$ be the translated limit along a subsequence
as in \cref{thm:graph-limit}. Put
$\Delta i_j=i_{\mathrm u}(u_j)-i_{\mathrm u}(w)$.
Then for all sufficiently large $j$ in this subsequence,
\begin{align}
 \Delta i_j&=n_-(D_j)-n_-(D_0),\label{eq:front-count}\\
 0\le\Delta i_j&\le\dim\ker J_w-1-\dim\ker J_{j,D}.
 \label{eq:front-nullity}
\end{align}
If $\ker J_w=\R\dot w$, then $i_{\mathrm u}(u_j)=i_{\mathrm u}(w)$
and $\ker J_{j,D}=\{0\}$. If in addition $m^-(w)=0$, then
\[
 \max\sigma(-J_{j,D})<0,\qquad
 \max\sigma(-J_{j,D})\longrightarrow0 .
\]
\end{corollary}
\begin{proof}
Since $x^-\ne x^+$, the length of each $u_j$ is at least
$|x^+-x^-|$. For \eqref{eq:mech-L} we have $E^*=0$ and
$\Cr(L)=W^{-1}(0)$. Hence \cref{ass:H} and
\eqref{eq:single-contact-main} hold. By \eqref{eq:front-linearization},
\[
 \Delta i_j=m_D^-(u_j)-m^-(w).
\]
Now \cref{thm:dirichlet-approximation,cor:mechanical} give
\eqref{eq:front-count} and \eqref{eq:front-nullity}.
If $\ker J_w=\R\dot w$, then \eqref{eq:front-nullity} yields
$\Delta i_j=\dim\ker J_{j,D}=0$. If also $m^-(w)=0$, the first
eigenvalue $\lambda_1(J_{j,D})$ is positive. By
\cref{lem:spectral-stability}, exactly one eigenvalue of $J_{j,D}$
tends to zero. It must be $\lambda_1(J_{j,D})$. Thus
$\max\sigma(-J_{j,D})=-\lambda_1(J_{j,D})\to0$.
\end{proof}
In the last case each $u_j$ is linearly stable for all large $j$,
but the exponential decay rate cannot be chosen uniformly in $j$.

\subsection{Local minimality for the Freidlin--Wentzell action}
For a diffusion with drift $-\nabla V$ and identity diffusion
matrix, the Freidlin--Wentzell Lagrangian \cite{FreidlinWentzell2012}
is given by
\begin{equation}\label{eq:FW-L}
 L_{\mathrm{FW}}(x,v)=\tfrac12|v+\nabla V(x)|^2
 =\tfrac12|v-\nabla V(x)|^2+2\nabla V(x)\cdot v.
\end{equation}
For paths joining $x^-$ to $x^+$, the last term integrates to
$2(V(x^+)-V(x^-))$. The square in the second expression vanishes along solutions of \(\dot x=\nabla V(x)\). For such a solution the second variation is nonnegative. To apply Theorem 5.4 we also need the dimension of its kernel.


\begin{corollary}\label[corollary]{cor:gradient-escape}
Let $V\in C^3(\R^n)$. Suppose that $x^-$ is a nondegenerate local
minimum of $V$ and $x^+$ is a nondegenerate critical point of $V$
of Morse index $r$. Let $\gamma_j$ satisfy \cref{ass:H} for
$L_{\mathrm{FW}}$. Suppose that the graph limit satisfies
\eqref{eq:single-contact-main} and let $w$ be the corresponding
connection in \cref{thm:graph-limit}. Then $\dot w=\nabla V(w)$
and, for all sufficiently large $j$ in the selected subsequence,
\begin{equation}\label{eq:escape-index-bound}
 m_D^-(\gamma_j)+\dim\ker J_{j,D}\le r-1 .
\end{equation}
If $r=1$, then $\gamma_j$ is a strict local minimum of the action
among $H^1$ paths with the same endpoints and travel time.
\end{corollary}
\Needspace{5\baselineskip}
\begin{proof}
By \eqref{eq:FW-L} the Euler--Lagrange equation for $w$ is
$\ddot w=D^2V(w)\nabla V(w)$. Put $g=\dot w-\nabla V(w)$. Then
\[
 \dot g=\ddot w-D^2V(w)\dot w=-D^2V(w)g .
\]
Since $D^2V(x^-)>0$ and $w(t)\to x^-$ as $t\to-\infty$,
there exist $c>0$ and $t_0<0$ such that $D^2V(w(t))\ge cI$
for $t\le t_0$. Hence
\[
 \frac12\frac{d}{dt}|g(t)|^2
 =-\langle D^2V(w(t))g(t),g(t)\rangle\le-c|g(t)|^2 .
\]
It follows that $|g(t)|\le e^{-c(t-s)}|g(s)|$ for $s<t\le t_0$.
By \eqref{eq:connection}, $g(s)\to0$ as $s\to-\infty$.
Thus $g(t)=0$ for $t\le t_0$. By uniqueness, $g=0$ on $\R$.

Since $L_{\mathrm{FW}}\ge0$ and $L_{\mathrm{FW}}(x^\pm,0)=0$,
we have $c_u(L_{\mathrm{FW}})=0$. Put $S_\pm=D^2V(x^\pm)$ and
$|S_\pm|=(S_\pm^2)^{1/2}$. At the equilibria we have
\[
 P_\pm=I,\qquad Q_\pm=S_\pm,\qquad R_\pm=S_\pm^2 .
\]
The Jacobi equation $\ddot\eta=S_\pm^2\eta$ is hyperbolic since
$S_\pm$ is invertible. On the stable and unstable spaces,
$\dot\eta=-|S_\pm|\eta$ and $\dot\eta=|S_\pm|\eta$, respectively.
Since $p=\dot\eta+S_\pm\eta$, we obtain
\[
 G_\pm^s=S_\pm-|S_\pm|,\qquad G_\pm^u=S_\pm+|S_\pm| .
\]
The two matrices in \eqref{eq:EP} are therefore $|S_-|$ and
$|S_+|$, both of which are positive definite.

As $\dot w=\nabla V(w)$, taking the second variation in
\eqref{eq:FW-L} gives, for $\eta\in C_c^\infty(\R;\R^n)$,
\begin{equation}\label{eq:FW-factorization}
 q[\eta]=\int_\R|\dot\eta-D^2V(w)\eta|^2\,dt.
\end{equation}
By density, \eqref{eq:FW-factorization} holds for every
$\eta\in H^1(\R)$. Hence $m^-(w)=0$ and
\[
 \ker J_w=\{\eta\in H^1(\R):\dot\eta=D^2V(w)\eta\}.
\]
Since $S_->0$, every solution of this first-order equation
decays exponentially as $t\to-\infty$. At $+\infty$ the space
of exponentially decaying solutions has dimension $r$, the
number of negative eigenvalues of $S_+$ \cite{Coppel1978}.
These solutions and their derivatives belong to $L^2(\R)$.
Consequently $\nu(w)=r$. Since $0\ne\dot w\in\ker J_w$, we have
$r\ge1$. Substituting $m^-(w)=0$ and $\nu(w)=r$ into
\eqref{eq:EP-nullity-bound} gives \eqref{eq:escape-index-bound}.

If $r=1$, then \eqref{eq:escape-index-bound} excludes both
negative and zero eigenvalues of $J_{j,D}$ for all large $j$.
Thus $\lambda_1(J_{j,D})>0$. By \eqref{eq:shifted-form-equivalence},
\[
 c_1\|\eta\|_{H^1}^2
 \le q_j[\eta]+c\|\eta\|_2^2
 \le \bigl(1+c/\lambda_1(J_{j,D})\bigr)q_j[\eta],
 \qquad \eta\in H_0^1(I_j).
\]
On each fixed interval the action is $C^2$ on the space of $H^1$
paths with prescribed endpoints. Indeed, on expanding the first
square in \eqref{eq:FW-L}, the mixed term integrates to
$V(x^+)-V(x^-)$. The potential $\tfrac12|\nabla V|^2$ is $C^2$
and $H^1$ embeds continuously into $C^0$. The coercivity estimate
above now implies that $\gamma_j$ is a strict local minimum at
its prescribed travel time.
\end{proof}

\end{document}